\documentclass[11pt, reqno]{amsart}

\usepackage[margin=1in]{geometry}  
\usepackage{graphicx}               
\usepackage{amsmath}              
\usepackage{amsfonts}              
\usepackage{bm}                        
\usepackage{amsthm}                
\usepackage{mathtools}             
\usepackage{esint}                     
\usepackage{color}
\usepackage{amssymb}             
\usepackage{aliascnt}
\usepackage[colorlinks]{hyperref}
\usepackage{tikz}                       
\usetikzlibrary{patterns}              
\usetikzlibrary{fadings}
\usetikzlibrary{decorations.markings}
\usepackage{subcaption}
\usepackage[english]{babel}
\usepackage[utf8]{inputenc}
\usepackage[T1]{fontenc}
\usepackage{soul}                     
\usepackage{enumitem}
\usepackage[noabbrev]{cleveref}

\newtheorem{thm}{Theorem}[section]
\newtheorem*{thm*}{Theorem}

\newaliascnt{lem}{thm}
\newtheorem{lem}[lem]{Lemma}
\aliascntresetthe{lem}

\newaliascnt{prop}{thm}
\newtheorem{prop}[prop]{Proposition}
\aliascntresetthe{prop}

\newaliascnt{cor}{thm}
\newtheorem{cor}[cor]{Corollary}
\aliascntresetthe{cor}

\newaliascnt{conj}{thm}

\aliascntresetthe{conj}

\newaliascnt{rmk}{thm}
\newtheorem{rmk}[rmk]{Remark}
\aliascntresetthe{rmk}

\newaliascnt{definition}{thm}

\aliascntresetthe{definition}

\newaliascnt{example}{thm}

\aliascntresetthe{example}

\crefname{thm}{theorem}{theorems}
\crefname{lem}{lemma}{lemmas}
\crefname{prop}{proposition}{propositions}
\crefname{cor}{corollary}{corollaries}
\crefname{conj}{conjecture}{conjectures}
\crefname{rmk}{remark}{remarks}
\crefname{definition}{definition}{definitions}
\crefname{example}{example}{examples}

\DeclareMathOperator{\loc}{loc}

\DeclareMathOperator{\dist}{dist}

\newcommand{\RR}{\mathbb{R}}     
      
\newcommand{\NN}{\mathbb{N}}     

\newcommand{\F}{\mathcal{F}} 
\newcommand{\G}{\mathcal{G}} 
 
\newcommand{\J}{\mathcal{J}}  

\newcommand{\LN}{\mathcal{L}^N}
\newcommand{\e}{\varepsilon}

\hypersetup{colorlinks = true, linkcolor = blue, citecolor = red}
         
\numberwithin{equation}{section}

\begin{document}


\title[]{Density estimates for heterogeneous double-well potentials}

\author[] {Giovanni Gravina} 
\address{Department of Mathematics and Statistics, Loyola University Chicago, Chicago, IL 60660}
\email {ggravina@luc.edu} 

\author[] {Giovanni Leoni} 
\address{Department of Mathematical Sciences, Carnegie Mellon University, Pittsburgh, PA 15213}
\email {giovanni@andrew.cmu.edu} 

\date{\today}

\begin{abstract}
We establish density estimates for local minimizers of phase-transition energies with spatially varying wells. We prove that the positive density of a super-level or sub-level set at the diffuse-interface scale propagates to all sufficiently large concentric balls contained in the domain. The proof combines a renormalization that fixes the wells, energy estimates, and barrier and iteration arguments adapted to the error terms generated by the spatial dependence of the phases. As a consequence, we obtain matching upper and lower bounds for the measure of the transition region, showing that it has the expected interfacial scaling, and establish the local uniform convergence of intermediate level sets to the limiting interface. These results extend the classical density estimates of Caffarelli and C\'ordoba to heterogeneous double-well potentials.
\end{abstract}

\maketitle

\section{Introduction}
In the classical paper \cite{MR252813}, Berger and Fraenkel studied the positive solution to the singularly perturbed Dirichlet problem
\begin{equation}
\label{Berger}
\left\{
\arraycolsep=1.4pt\def\arraystretch{1.6}
\begin{array}{rll}
\e^2 \Delta u = & g^2 u^3 - u & \text{ in } \Omega,\\
u = & 0 & \text{ on } \partial\Omega,
\end{array}
\right.
\end{equation}
where $\Omega \subset \RR^N$ is a smooth bounded domain, $\e > 0$, and $g \colon \overline{\Omega} \to (0, \infty)$ is a smooth function. For $N \le 3$, they rigorously justified the method of matched asymptotic expansions and, for every $M \in \NN$, they constructed an approximation $v_M(\cdot, \e)$ to the positive solution $u_{\e}$ such that
\[
\|u_{\e} - v_M(\cdot, \e)\|_{L^\infty(\Omega)} \le C_M \e^{M + 1}
\]
for all $\e > 0$ sufficiently small. The approximation $v_M$ combines an interior expansion, whose leading term is $1/g$, with a boundary layer expansion.

The Dirichlet problem \eqref{Berger} has a variational formulation. Indeed, if we consider the functional
\begin{equation}
\label{Feps-def}
\mathcal{F}_{\e}(v) \coloneqq \int_{\Omega} \left(\e|\nabla v|^2 + \frac{1}{\e}W(x, v)\right)\,dx, \qquad v \in H^1_0(\Omega),
\end{equation}
with
\begin{equation}
\label{bergerW}
W(x, p) = \frac{1}{2} \left(g(x) p^2 - \frac{1}{g(x)}\right)^2,
\end{equation}
we see that the Euler--Lagrange equation of $\F_\e$ is precisely the equation in \eqref{Berger}. Observe that $W$ is a double-well potential whose wells are the spatially dependent values $-1/g(x)$ and $1/g(x)$. Moreover, for $\e > 0$ sufficiently small, the positive solution $u_{\e}$ constructed by Berger and Fraenkel in \cite{MR252813} can be obtained by minimizing $\F_\e$.

The variational formulation \eqref{Feps-def} of \eqref{Berger} makes higher-order $\Gamma$-convergence a natural framework for studying the asymptotic behavior of minimizers and of the minimum energy. Higher-order $\Gamma$-developments seek to identify the energy contributions beyond the leading order, including those arising from the boundary layer. Thus, they provide a rigorous alternative to matched asymptotic expansions. We refer to \cite{MR3995036} for an example where this program has been carried out successfully for a different singularly perturbed boundary value problem.

For a spatially independent double-well potential $W = W(p)$, Fonseca, Kreutz, and the second author \cite{MR4999779, MR5103957} studied the second-order $\Gamma$-development of the Cahn--Hilliard energy under Dirichlet boundary conditions in a regime without limiting interfaces. An essential ingredient in their analysis is the density estimate of Caffarelli and C\'{o}rdoba \cite{MR1310848}. This estimate shows that if one of the two phases occupies a given fraction of a ball of radius $\e$, then this phase occupies a definite fraction of every larger concentric ball contained in $\Omega$.

More precisely, let $u_{\e}$ be a local minimizer of the functional in \eqref{Feps-def}, where the potential $W$ may depend on $x$ but has fixed wells at $-1$ and $1$. We identify $u_{\e}$ with its continuous representative. To state the result of Caffarelli and C\'{o}rdoba, let $B_{\e R}(x_0) \subset \Omega$ and set $v(y) \coloneqq u_{\e}(x_0 + \e y)$. Denoting by $\F_\e(u; U)$ the energy of $u$ in $U$, and by $B_R$ the ball $B_R(0)$, we have
\[
\F_\e(u_{\e}; B_{\e R}(x_0)) = \e^{N - 1} \int_{B_R} \left(|\nabla v(y)|^2 + W(x_0 + \e y, v(y))\right)\,dy.
\]
We denote the rescaled potential again by $W$.

\begin{thm}[Theorem 1 in \cite{MR1310848}]
\label{CC-thm} 
Assume that $W$ satisfies the following conditions.
\begin{enumerate}[label=(CC.\arabic*), ref=CC.\arabic*]
\item \label{CC1} $0 \le W \le 1$;
\item \label{CC2} $W(x, -1) = W(x, 1) = 0$, for every $x \in \Omega$;
\item \label{CC3} There exists a decreasing, strictly positive function $\gamma \colon [0, 1) \to \RR$ such that 
\[
\inf_{\substack{|p| < \lambda \\ x \in \Omega}} W(x, p) \ge \gamma(\lambda);
\]
\item \label{CC4} There exist $\delta \in [0, 2]$ and $\lambda \in (0, 1)$ such that 
\begin{itemize}
\item[$(i)$] $W(x, p) \ge C(1 - |p|)^{\delta}$ if $\lambda < |p| < 1$;
\item[$(ii)$] If $\delta \in (0, 2]$, $W_p$ is continuous on $\Omega \times (-1, 1)$ and satisfies the estimates 
\[
W_p(x, -1 + s) \ge Cs^{\delta - 1}, \qquad W_p(x, 1 - s) \le -Cs^{\delta - 1}
\]
if $s < \lambda$;
\item[$(iii)$] If $\delta = 2$, $p \mapsto W_p(x, p)$ is increasing near $\pm 1$. 
\end{itemize}
\end{enumerate}
Let $u$ with $|u| \le 1$ be a local minimizer of 
\[
\G(v) \coloneqq \int_{B_R(0)} \left(|\nabla v|^2 + W(x, v)\right)\,dx,
\]
and assume that $\LN \left(\{u > \lambda\} \cap B_{1}(0)\right) \ge \mu_0 > 0$. Then there exists a positive constant $c$, depending only on $N, \lambda, \mu_0$, and $W$, such that for any $\rho \in (1, R)$,
\[
\LN \left(\{u > \lambda\} \cap B_{\rho}(0)\right) \ge c\rho^N.
\]
\end{thm}

Returning to the original variables, it follows from \Cref{CC-thm} that if
\[
u_{\e} \to \chi_{\Omega_1} - \chi_{\Omega \setminus \Omega_1}
\]
in $L^1_{\loc}(\Omega)$, then, up to modifying $\Omega_1$ on a set of
measure zero, for every $c \in (-1, 1)$ the intermediate level sets $\{u_{\e} = c\}$ converge locally uniformly to $\partial\Omega_1 \cap \Omega$ (see Theorem~2 in \cite{MR1310848}).

The density estimates of Caffarelli and C\'ordoba have proved remarkably robust and have been extended in several directions. Valdinoci \cite{MR2099113} adapted their argument to phase-transition energies with spatially dependent coefficients, while Alikakos and Fusco \cite{MR3393249} established analogous estimates for vector-valued minimizers associated with multi-well potentials. Farina and Valdinoci \cite{MR2413100} developed a density theory for quasiminimal phase transitions. Density estimates have also played an important role in the study of nonlocal phase-transition models; see, among others, the works of Savin and Valdinoci \cite{MR2873236, MR3133422}, and Sire and Valdinoci \cite{MR2956322}. In the presence of degenerate double-well potentials, Dipierro, Farina, and Valdinoci \cite{MR3890785} obtained density estimates covering a broad class of nonstandard behaviors near the wells. More recently, Dipierro, Farina, Giacomin, and Valdinoci \cite{MR5016077} considered a model combining local and nonlocal interactions in the presence of degenerate double-well potentials.

In all these results the wells are fixed, even when $W$ depends on $x$. In the problem \eqref{Berger} of Berger and Fraenkel \cite{MR252813}, however, the wells are $-1/g(x)$ and $1/g(x)$. Motivated by this problem, we are currently working on extending the second-order $\Gamma$-development obtained in \cite{MR4999779, MR5103957} to the functional
\eqref{Feps-def} in the case of spatially varying wells. A crucial preliminary step is to establish the density estimates of Caffarelli and C\'{o}rdoba \cite{MR1310848} for such potentials. This is the goal of the present paper. More precisely, we allow the zero set
\[
\mathcal{N}(x) \coloneqq \{p : W(x, p) = 0\}
\]
to depend on $x \in \Omega$. 

Phase-transition models with spatially dependent wells arise naturally in the study of heterogeneous materials and nonisothermal phase transitions. The first-order $\Gamma$-limit of the corresponding energies was studied in the scalar case by Sternberg \cite{MR930124} and Bouchitt\'e \cite{MR1036589}. In the case of a double-well potential $W$ vanishing at $a(x)$ and $b(x)$, with $a(x) < b(x)$, and under the hypotheses of the corresponding convergences results, the interior contribution to the first-order $\Gamma$-limit is a weighted perimeter with surface tension
\[
\sigma(x) \coloneqq 2\int_{a(x)}^{b(x)} \sqrt{W(x,p)}\,dp.
\]
Prescribed Dirichlet data may give rise to an additional boundary term. These results were subsequently extended to the vectorial case of a potential with finitely many spatially dependent wells by Cristoferi and the first author \cite{MR4280521}. In this setting, the surface tension between any two phases is given by a degenerate geodesic distance between the corresponding wells. 

The interplay between homogenization and phase separation was investigated by Cristoferi, Fonseca, and Ganedi \cite{MR4633768}, who identified the zeroth- and first-order $\Gamma$-limits in the regime in which the scale of phase separation is smaller than that of the heterogeneities, allowing for spatially dependent and possibly discontinuous wells. The opposite regime was studied in \cite{MR4898688} in the case of fixed wells. More recently, Davoli and Tasso \cite{DT25} obtained a sharp-interface limit for a nonlocal phase-transition model with spatially dependent wells. In the context of evolution problems, Ganedi, Marveggio, and Stinson \cite{MR4972745} established, under a suitable energy convergence assumption, the convergence of solutions of a heterogeneous Allen--Cahn equation to a weighted mean curvature flow.

In the present paper, we focus on the behavior of local minimizers at the diffuse-interface scale. In addition to the density estimates, we establish the local uniform convergence of intermediate level sets to the limiting interface. To be precise, in the following we let $\Omega \subset \RR^N$ be open and bounded, and consider the energy functional $\F_\e$ defined in \eqref{Feps-def}. We assume that the potential $W \colon \Omega \times \RR \to [0,\infty)$ satisfies the following conditions.

\begin{enumerate}[label=(H.\arabic*), ref=H.\arabic*]
\item \label{H1} The function $W$ is Carath\'eodory and, for every $K > 0$,
\[
\operatorname*{ess\,sup}_{x \in \Omega} \sup_{|p| \le K} W(x, p) < \infty.
\]
Moreover, for $\LN$-a.e.\@ $x \in \Omega$, $W(x, p) = 0$ if and only if $p \in \{a(x), b(x)\}$, where $a, b \in W^{2,\infty}(\Omega)$ and $a \le b$.

\item \label{H2}
There exists $d_0 > 0$ such that
\[
b(x) - a(x) \ge 2d_0
\]
for every $x \in \Omega$.

\item \label{H3}
For $\LN$-a.e.\@ $x \in \Omega$, the map $p \mapsto W(x, p)$ is differentiable. Moreover,
$\partial_pW$ is measurable on $\Omega \times \RR$ and, for every $K > 0$,
\[
\operatorname*{ess\,sup}_{x \in \Omega} \sup_{|p| \le K} |\partial_p W(x, p)| < \infty.
\]

\item \label{H4}
The function $W$ is locally uniformly coercive away from the wells in the sense that for every $K > 0$ and every $\lambda > 0$, there exists $\gamma_{K}(\lambda) > 0$ such that
\[
\operatorname*{ess\,inf}_{x \in \Omega} \left\{ \inf_{\substack{|p| \le K \\ \dist(p, \mathcal{N}(x)) \ge \lambda}} W(x,p) \right\} \ge \gamma_K(\lambda),
\]
where $\mathcal{N}(x) \coloneqq\{a(x), b(x)\}$.

\item \label{H5}
Set
\[
m(x) \coloneqq \frac{a(x) + b(x)}{2}, \qquad d(x) \coloneqq \frac{b(x) - a(x)}{2},
\]
and define the normalized potential
\[
\widehat{W}(x, s) \coloneqq W(x, m(x) + d(x) s).
\]
There exist $\delta \in (1,2]$, $\ell \in(0, 1)$, and $c_* > 0$ such that, for $\LN$-a.e.\@ $x \in \Omega$ and every $t \in (0, \ell)$,
\[
\widehat{W}(x, -1 + t) \ge c_* t^\delta, \qquad \widehat{W}(x, 1 - t) \ge c_* t^\delta,
\]
and
\[
\partial_s \widehat{W}(x, -1 + t) \ge c_* t^{\delta - 1}, \qquad \partial_s \widehat{W}(x, 1 - t) \le -c_* t^{\delta - 1}.
\]
\end{enumerate}

\begin{rmk}
We mention that a prototypical example of a double-well potential satisfying \eqref{H1}--\eqref{H5} is given by
\begin{equation}
\label{W-example}
W(x, p) \coloneqq k(x) (p - a(x))^2 (p - b(x))^2,
\end{equation}
where $a, b \in W^{2, \infty}(\Omega)$, $b - a \ge 2d_0$, and $k \in L^{\infty}(\Omega)$ is such that $k \ge k_0 > 0$ $\LN$-a.e.\@ in $\Omega$. In terms of the normalized variable introduced above, the potential in
\eqref{W-example} takes the form
\[
W(x, m(x) + d(x)s) = k(x) d(x)^4 (1 - s^2)^2,
\]
and therefore corresponds to the quadratic nondegeneracy case $\delta = 2$ in \eqref{H5}. Notice that if we set 
\[
- a(x) = b(x) \coloneqq \frac{1}{g(x)}
\] 
for a given $g \in W^{2, \infty}(\Omega)$ with $0 < g_- \le g \le g_+ < \infty$ and define
\[
k(x) \coloneqq \frac{1}{2}g(x)^2,
\]
then \eqref{W-example} reduces to the potential in \eqref{bergerW}.
\end{rmk}

Our main result reads as follows.

\begin{thm}
\label{density-statement}
Let $N \ge 2$, let $\Omega \subset \RR^N$ be open and bounded, and let $\F_\e$ be defined as in \eqref{Feps-def}. Assume that $W$ satisfies \eqref{H1}--\eqref{H5}, and let $u \in H^1_{\loc}(\Omega)$ be a local minimizer of $\F_\e$ satisfying
\[
\|u\|_{L^\infty(\Omega)}\le M.
\]
Fix $\theta \in(-1, 1)$, $\kappa > 0$, and $\mu_0 > 0$. Then there exist positive constants $c$, $r_0$, $r_1$, and $\e_0$, depending only on $N$, $\theta$, $\kappa$, $\mu_0$, $M$, $\Omega$, and the structural constants in \eqref{H1}--\eqref{H5}, such that the following holds for every $0 < \e \le \e_0$. If $x_0 \in \Omega$ is such that $B_{\kappa \e}(x_0) \Subset \Omega$ and
\begin{equation}
\label{density-assumption}
\LN\left( \{u > m + \theta d\} \cap B_{\kappa \e}(x_0) \right) \ge \mu_0 \e^N,
\end{equation}
then
\begin{equation}
\label{density-conclusion}
\LN\left( \{u > m + \theta d\} \cap B_r(x_0) \right) \ge c r^N
\end{equation}
for every $r \ge r_0 \e$ such that $B_{r + r_1 \e}(x_0) \Subset \Omega$. The analogous statement holds for sub-level sets: if
\[
\LN\left( \{u < m + \theta d\} \cap B_{\kappa \e}(x_0) \right) \ge \mu_0 \e^N,
\]
then
\[
\LN\left( \{u < m + \theta d\} \cap B_r(x_0) \right) \ge c r^N
\]
for every $r \ge r_0 \e$ such that $B_{r + r_1 \e}(x_0) \Subset \Omega$.
\end{thm}

As a consequence of \Cref{density-statement}, we also obtain the following extension of Theorem 2 in \cite{MR1310848}. Roughly speaking, if $\e_j \to 0^+$ and $\{u_j\}$ is a uniformly bounded sequence of local minimizers of $\F_{\e_j}$ such that
\[
u_j \to a \chi_{\Omega \setminus E} + b \chi_E
\]
in $L^1_{\loc}(\Omega)$, then, for a suitable representative of $E$, the intermediate level sets $\{u_j = m + \theta d\}$ converge locally in the Hausdorff sense to $\partial E \cap \Omega$, uniformly with respect to $\theta$ in compact subsets of $(-1, 1)$. We refer to \Cref{uniform-convergence-prop} below for the precise statement.

Finally, we remark that compared with the assumptions in the classical density estimates, we impose stronger control on the derivative of the potential near the wells and restrict the nondegeneracy exponent to $\delta \in (1, 2]$. The stronger derivative control is used in the energy estimates and in the treatment of the barrier near the wells. On the other hand, our argument does not require the monotonicity assumption on the derivative near the wells in the quadratic case that appears in the classical density estimates; see \eqref{CC4}$(iii)$ in \Cref{CC-thm}. For further discussion, see \Cref{convexity-remark} below.

\subsection{Outline of the paper}
The paper is organized as follows. In \Cref{prelim-section} we collect some preliminary results used in the proof of \Cref{density-statement}, including a Caccioppoli inequality, the construction of a barrier, and an iteration lemma. \Cref{EE-section} is devoted to obtaining an energy estimate. In \Cref{ren-section} we introduce the rescaling at the diffuse-interface scale and a renormalization that fixes the wells. These tools are then used in \Cref{density-section} to prove the density estimates. Finally, in \Cref{consequences-section} we derive bounds for the measure of the transition region and establish the local uniform convergence of intermediate level sets to the limiting interface.

\subsection{AI use declaration}
An earlier proof of \Cref{induction-lemma} was suggested by AI. Additionally, the authors used AI tools to review the mathematical arguments and proofread the manuscript. The authors independently checked, verified, and edited all AI-assisted content, and take full responsibility for the accuracy of the final work.

\section{Preliminary results}
\label{prelim-section}
For the convenience of the reader, in this section we collect a few definitions and tools used throughout the paper.

When we wish to emphasize the domain of integration, we use the notation
\[
\F_\e(u; U) \coloneqq \int_U \left( \e |\nabla u|^2 + \frac{1}{\e} W(x, u) \right)dx.
\]
When $U = \Omega$, we simply write $\F_\e(u)$. We also recall that $u \in H^1_{\loc}(\Omega)$ is a local minimizer of $\F_\e$ in $\Omega$ if for every $U \Subset \Omega$ we have $\F_{\e}(u; U) < \infty$ and
\[
\F_\e(u; U) \le \F_\e(u + \varphi; U)
\]
for every $\varphi \in H^1_0(U)$.

Since boundedness is one of the assumptions in our main result (see \Cref{density-statement}), the next lemma gives a simple sufficient condition for the boundedness of minimizers.
\begin{lem}
\label{truncation-lemma}
Let $\Omega \subset \RR^N$ be open and bounded, let $\F_{\e}$ be given as in \eqref{Feps-def}, and assume that $W$ satisfies \eqref{H1}. Additionally, suppose that there exists $M > 0$ such that 
\[
W(x, \pi_{[-M, M]}(p)) \le W(x, p)
\]
for $\LN$-a.e.\@ $x \in \Omega$ and all $p \in \RR$, where $\pi_{[-M, M]}(p)$ denotes the projection of $p$ onto the interval $[-M, M]$. Let $u_0 \in H^1(\Omega) \cap L^\infty(\Omega)$ be given and let $u$ be a minimizer of $\F_\e$ in the class $u_0 + H^1_0(\Omega)$. Assume that $\|u_0\|_{L^{\infty}(\Omega)} \le M$. Then 
\[
\|u\|_{L^{\infty}(\Omega)} \le M.
\]
\end{lem}

\begin{proof}
Let
\[
w \coloneqq \pi_{[-M, M]}(u),
\]
and observe that $w \in u_0 + H^1_0(\Omega)$. Moreover, as one can readily check, for $\LN$-a.e.\@ $x \in \Omega$ we have that 
\[
|\nabla w(x)| \le |\nabla u(x)| \qquad \text{ and } \qquad W(x, w(x)) \le W(x, u(x)).
\]
Therefore,
\[
\F_{\e}(w) \le \F_{\e}(u).
\]
To conclude it is enough to notice that we must necessarily have $u = w$ $\LN$-a.e.\@ in $\Omega$. Indeed, since $w$ is an admissible competitor, the minimality of $u$ gives $\F_\e(w) = \F_\e(u)$. Consequently, we must have
\[
\int_{\Omega} |\nabla (u - w)|^2\,dx = \int_{\Omega} |\nabla u|^2 - |\nabla w|^2 \,dx = \frac{1}{\e^2} \int_{\Omega} W(x, w) - W(x, u)\,dx \le 0.
\]
Since $u - w \in H^1_0(\Omega)$, the desired result follows from Poincar\'e's inequality.
\end{proof}

\begin{rmk} 
It is worth noting that for the potential in \eqref{W-example}, the map $p \mapsto W(x, p)$ is decreasing on $(- \infty, a(x))$ and increasing on $(b(x), \infty)$. Therefore, letting $w$ be the projection of $u$ onto the interval $[\inf_{\Omega} a, \sup_{\Omega} b]$, one readily obtains $\F_{\e}(w) \le \F_{\e}(u)$.
\end{rmk}

The next lemma provides a local gradient estimate needed below in the proof of the energy estimate (see \Cref{EE-statement}).

\begin{lem}[Caccioppoli inequality]
Let $\Omega \subset \RR^N$ be open and bounded, let $\F_{\e}$ be given as in \eqref{Feps-def}, and assume that $W$ satisfies \eqref{H1} and \eqref{H3}. Assume that $u \in H^1_{\loc}(\Omega) \cap L^{\infty}(\Omega)$ is a local minimizer of $\F_{\e}$ and let $B_{2r}(x_0) \Subset \Omega$. Then
\begin{equation}
\label{caccioppoli}
\e \int_{B_r(x_0)} |\nabla u|^2\,dx \le \frac{C\e}{r^2} \int_{B_{2r}(x_0)} u^2\,dx + \frac{1}{\e} \int_{B_{2r}(x_0)} \left| u\,\partial_p W(x, u)\right|\,dx,
\end{equation}
where $C > 0$ is independent of $u$, $r$, and $\e$. Moreover, suppose that $\|u\|_{L^\infty(\Omega)} \le M$ and set
\[
C_M \coloneqq \operatorname*{ess\,sup}_{x \in \Omega} \sup_{|p| \le M} |\partial_p W(x, p)|.
\]
Then
\begin{equation}
\label{M-caccioppoli}
\e \int_{B_r(x_0)} |\nabla u|^2\,dx \le C \left( \e M^2 r^{N - 2} + \frac{M C_M r^N }{\e} \right).
\end{equation}
\end{lem}

\begin{proof}
The proof is classical but included for the reader's convenience. Let $\psi \in C_c^\infty(B_{2r}(x_0); [0, 1])$ be such that $\psi \equiv 1$ in $B_r(x_0)$ and $|\nabla \psi| \le C/r$. Since $\psi^2 u \in H_0^1(B_{2r}(x_0))$, extending it to zero outside $B_{2r}(x_0)$, we may use it as a test function in the Euler--Lagrange equation satisfied by $u$. This yields
\[
2\e \int_{B_{2r}(x_0)} \psi^2 |\nabla u|^2\,dx + 4\e \int_{B_{2r}(x_0)} \psi u \nabla u \cdot \nabla \psi\,dx + \frac{1}{\e} \int_{B_{2r}(x_0)} \psi^2 u \partial_p W(x,u)\,dx = 0.
\]
Rearranging terms, we obtain
\[
2\e \int_{B_{2r}(x_0)}\psi^2|\nabla u|^2\,dx \le 4\e \int_{B_{2r}(x_0)} \psi |u| |\nabla u| |\nabla \psi|\,dx + \frac{1}{\e} \int_{B_{2r}(x_0)} \psi^2\left|u\,\partial_p W(x,u)\right|\,dx,
\]
and applying Young's inequality to the first term on the right-hand side gives
\[
\e \int_{B_{2r}(x_0)} \psi^2 |\nabla u|^2\,dx \le 4\e \int_{B_{2r}(x_0)} u^2 |\nabla\psi|^2\,dx + \frac{1}{\e} \int_{B_{2r}(x_0)} \psi^2 |u\,\partial_p W(x,u)|\,dx.
\]
Recalling the properties of the cut-off function $\psi$, the desired estimate \eqref{caccioppoli} follows immediately. Finally, \eqref{M-caccioppoli} is an immediate consequence of \eqref{caccioppoli}; this completes the proof. 
\end{proof}

We also record the following standard interior gradient estimate for solutions of Poisson's equation, which will be used in the sequel. The result is due to Bethuel, Brezis and H\'elein; for a proof we refer the reader to Lemma A.1 in \cite{MR1261720}.

\begin{lem}
\label{interior-gradient-estimate}
Let $\Omega \subset \RR^N$ be an open, bounded set and let $f \in L^{\infty}(\Omega)$. Assume that $u \in H^1(\Omega) \cap L^{\infty}(\Omega)$ is a weak solution to 
\[
\Delta u = f
\]
in $\Omega$. Then, for every $x \in \Omega$, we have that 
\[
|\nabla u(x)|^2 \le C \left(\|u\|_{L^{\infty}(\Omega)}\|f\|_{L^{\infty}(\Omega)} + \frac{1}{\dist^2(x, \partial \Omega)}\|u\|_{L^{\infty}(\Omega)}^2\right),
\]
where $C$ is a positive constant depending only on $N$.
\end{lem}

We conclude the section with two technical results: the first constructs a barrier function used in the proof of \Cref{density-statement} which pushes the order parameter toward one of the wells; the second result provides an inductive argument that propagates the initial positive measure of the superlevel set from a fixed small ball to successively larger balls. We remark that density estimates are typically obtained through an induction argument. The main difference in our setting is the presence of an additional $\e$-dependent error term (see \eqref{induction-assumption} below).

\begin{lem}
\label{h-lemma-def}
Let $k \in \NN$,  $T \ge 1$, $\Theta \in (0, 1)$, and $M_* > 0$ be given. Then there exists $h \in C^2(B_{(k + 1)T}(0); [-1, M_*])$ such that $h = M_*$ on $\partial B_{(k + 1)T}(0)$, 
\[
(h + 1) + |\nabla h| + |D^2 h| \le C_*e^{-\Theta T(k + 1 - j)} \qquad \text{ in } B_{jT}(0) \setminus B_{(j - 1)T}(0)
\]
for all $j = 1, \dots, k$, and 
\[
|\nabla h| + |D^2 h| \le C_* \Theta (h + 1) \qquad \text{ in } B_{(k + 1)T}(0).
\]
Here $C_* > 0$ depends only on $N$ and $M_*$.
\end{lem}

\begin{proof}
The proof follows from a minor modification of the construction used in the proof of Theorem~10.1 in \cite{MR2099113}. We provide the explicit formula and note that the only difference is that the prefactor in the exponential function that prescribes how the barrier separates from $-1$ is chosen in such a way that the function attains the value $M_*$ on the boundary of the domain.

Define $\Phi \colon [0,1] \to \RR$ and $\Psi \colon [1, (k + 1)T] \to \RR$ by
\[
\Phi(\rho) \coloneqq (M_* + 1)e^{\Theta\left[\frac{3}{8}\rho^6 - \frac{5}{4}\rho^4 + \frac{15}{8}\rho^2 - (k + 1)T \right]} - 1
\]
and 
\[
\Psi(\rho) \coloneqq (M_* + 1)e^{\Theta [\rho - (k + 1)T]} - 1.
\]
Let $\overline{h} \colon [0, (k + 1)T] \to \RR$ be defined by
\[
\overline{h}(\rho) \coloneqq
\begin{cases}
\Phi(\rho), & 0 \le \rho \le 1,\\
\Psi(\rho), & 1 \le \rho \le (k+1)T,
\end{cases}
\]
and set
\[
h(y) \coloneqq \overline{h}(|y|).
\]
A direct computation shows that $\Phi$ and $\Psi$ agree up to second order at $\rho = 1$. Hence $h$ has the required regularity, and the remaining properties follow directly from its definition.
\end{proof}

\begin{lem}
\label{induction-lemma}
Let $N \ge 2$ and let $\{a_j\}_{j \in \NN}$ be a sequence of nonnegative numbers. Set 
\[
S_k \coloneqq \sum_{j = 1}^k a_j.
\]
Assume that $a_1 \ge \mu_0 > 0$ and that for all $k = 1, \dots, K - 1$ we have
\begin{equation}
\label{induction-assumption}
C S_k^{\frac{N - 1}{N}} \le a_{k + 1} + \sum_{j = 1}^k \gamma^{k + 1 - j}a_j + \Lambda \e^2 [(k + 1)T]^N,
\end{equation}
where $C, \Lambda, T > 0$, $\gamma, \e \in (0, 1)$, and $K \in \NN$. Fix $D > 0$. Then there exists a positive constant $c$ that depends on $N, C, \Lambda, T, \gamma, \mu_0$, and $D$ (independent of $\e$ and $K$) such that
\[
S_K \ge cK^N
\]
for every $K \in \NN$ satisfying $\e K T \le D$.
\end{lem}

\begin{proof}
For $K \ge 2$, summing \eqref{induction-assumption} for $k = 1, \dots, K - 1$, we obtain
\[
C \sum_{k = 1}^{K - 1} S_k^{\frac{N - 1}{N}} \le S_K - a_1 + \sum_{k = 1}^{K - 1} \sum_{j = 1}^k \gamma^{k + 1 - j} a_j + \Lambda \e^2 T^N \sum_{k = 1}^{K - 1}(k + 1)^N.
\]
Changing the order of summation gives
\[
\sum_{k = 1}^{K - 1} \sum_{j = 1}^k \gamma^{k + 1 - j} a_j = \sum_{j = 1}^{K - 1} a_j \sum_{k = j}^{K - 1} \gamma^{k + 1 - j} \le \frac{\gamma}{1 - \gamma} S_{K - 1}.
\]
In turn, recalling that $a_j$ is nonnegative for all $j$, by the elementary estimate
\[
\sum_{k = 1}^{K - 1}(k + 1)^N \le K^{N + 1},
\]
it follows that
\begin{align*}
C \sum_{k = 1}^{K - 1} S_k^{\frac{N - 1}{N}} & \le S_K - a_1 + \frac{\gamma}{1 - \gamma}S_{K - 1} + \Lambda \e^2 T^N K^{N + 1} \\ 
& \le \frac{1}{1 - \gamma} S_K + \Lambda \e^2 T^N K^{N + 1}.
\end{align*}
Rearranging the terms in the previous inequality, we obtain
\begin{equation}
\label{summed-induction-estimate}
S_K \ge C(1 - \gamma) \sum_{k = 1}^{K - 1} S_k^{\frac{N - 1}{N}} - \Lambda(1 - \gamma) \e^2 T^N K^{N + 1}.
\end{equation}
Set
\[
L \coloneqq \frac{C(1 - \gamma)}{2N}
\]
and define
\begin{equation}
\label{m-e0-def}
m \coloneqq \min \left\{ \mu_0, \left(\frac{L}{2^N}\right)^N \right\} \qquad \text{ and } \qquad \e_0 \coloneqq \min \left\{ 1, \frac{m}{\Lambda(1-\gamma) D T^{N - 1}} \right\}.
\end{equation}
Suppose first that $0 < \e \le \e_0$. We prove by induction that $S_K \ge m K^N$. The claim holds for $K = 1$, since $S_1 = a_1 \ge \mu_0 \ge m$. Assume that $S_k \ge m k^N$ for $k = 1,  \dots, K - 1$. Using \eqref{summed-induction-estimate} and
\[
\sum_{k = 1}^{K - 1}k^{N - 1} \ge \frac{(K - 1)^N}{N},
\]
we obtain
\[
S_K \ge A_K + B_K,
\]
where
\[
A_K \coloneqq L m^{\frac{N - 1}{N}}(K - 1)^N \qquad \text{ and } \qquad B_K \coloneqq A_K - \Lambda(1 - \gamma) \e^2 T^N K^{N + 1}.
\]
Since $K \ge 2$, by \eqref{m-e0-def} it follows that
\begin{equation}
\label{AKbound}
A_K \ge L m^{\frac{N - 1}{N}} \left(\frac{K}{2}\right)^N \ge m K^N.
\end{equation}
Furthermore, using $\e KT\le D$ and \eqref{AKbound}, we obtain
\[
B_K \ge m K^N - \Lambda(1 - \gamma) \e^2 T^N K^{N + 1} \ge (m - \Lambda(1 - \gamma)D \e T^{N - 1}) K^N.
\]
Observe that \eqref{m-e0-def} implies that $B_K \ge 0$ for $\e \le \e_0$. In turn, this shows that $S_K \ge A_K \ge m K^N$, and the induction is complete. Suppose now that $\e_0 < \e < 1$. Since $\e KT \le D$, we have
\[
K \le \frac{D}{\e T} < \frac{D}{\e_0T}.
\]
Since the sequence $\{S_K\}_{K \in \NN}$ is nondecreasing,
\[
S_K \ge a_1 \ge a_1 \left(\frac{\e_0 T}{D}\right)^N K^N \ge \mu_0 \left(\frac{\e_0 T}{D}\right)^N K^N.
\]
Therefore, the desired estimate holds for
\[
c \coloneqq \min \left\{ \mu_0, \left(\frac{L}{2^N} \right)^N, \mu_0 \left(\frac{\e_0 T}{D}\right)^N \right\},
\]
and the proof is complete.
\end{proof}


\section{Energy estimate}
\label{EE-section}
A standard ingredient in the proof of density estimates is an upper bound showing that the energy has the expected surface scaling on balls whose radius is larger than the diffuse length scale. More precisely, one seeks an estimate of the form
\[
\F_\e(u; B_r(x_0))\le Cr^{N - 1}
\]
for $r \ge c_0 \e$, provided also that the ball remains a distance of order $\e$ away from $\partial \Omega$. In the present heterogeneous setting, the spatial variation of the wells produces an additional bulk contribution that scales as $\e r^N$. For small values of $\e$, this term is comparable or even lower order with respect to the surface energy $r^{N - 1}$. This is made precise in the following proposition.

\begin{prop}
\label{EE-statement}
Let $\Omega \subset \RR^N$ be open and bounded, let $\F_\e$ be given as in \eqref{Feps-def}, and assume that $W$ satisfies \eqref{H1} and \eqref{H3}. Let $u \in H^1_{\loc}(\Omega)$ be a local minimizer of $\F_\e$ such that $\|u\|_{L^\infty(\Omega)} \le M$. Then there exists a constant $C > 0$, depending only on $N$, $M$, $\|a\|_{L^\infty(\Omega)}$, $\|\nabla a\|_{L^{\infty}(\Omega)}$, and the bounds for $W$ in \eqref{H1} and \eqref{H3}, such that
\[
\F_\e(u; B_r(x_0)) \le C \left(\e r^N + r^{N - 1}\right)
\]
for every $x_0 \in \Omega$ and every $r \ge \e$ such that $B_{r + 2\e}(x_0) \Subset \Omega$. In particular, if $\e \operatorname{diam}(\Omega) \le 1$, then
\[
\F_\e(u; B_r(x_0)) \le Cr^{N - 1}.
\]
\end{prop}

\begin{proof}
Fix $x_0 \in \Omega$ and $r \ge \e$ such that $B_{r + 2\e}(x_0) \Subset \Omega$, and set
\[
A_{r, \e}(x_0) \coloneqq B_{r + \e}(x_0) \setminus B_r(x_0).
\]
Let $\eta \in W^{1,\infty}(B_{r + 2\e}(x_0); [0, 1])$ be such that $\eta = 0$ in $B_r(x_0)$, $\eta = 1$ in $B_{r + 2\e}(x_0) \setminus B_{r + \e}(x_0)$, and
$|\nabla \eta| \le C/\e$. Define
\[
w \coloneqq (1 - \eta) a + \eta u.
\]
Observe that $w = u$ outside $B_{r + \e}(x_0)$, and therefore the function $w - u \in H^1_0(B_{r + \e}(x_0))$. In particular, $w$ is an admissible competitor. By the local minimality of $u$ and the fact that $r \mapsto \F_\e(u; B_r(x_0))$ is non-decreasing, we obtain
\[
\F_\e(u; B_r(x_0)) \le \F_\e(w; B_{r + \e}(x_0)).
\]
Since by construction $w = a$ in $B_r(x_0)$ and $W(x, a(x)) = 0$ for $\LN$-a.e.\@ $x \in \Omega$,
\[
\F_\e(w;B_r(x_0)) = \e \int_{B_r(x_0)}|\nabla a|^2\,dx \le C\e r^N.
\]
Therefore, it remains to estimate the energy of $w$ in $A_{r, \e}(x_0)$. To this end, let
\[
K \coloneqq \max\left\{M, \|a\|_{L^\infty(\Omega)}\right\}.
\]
Since $w$ is a convex combination of $u$ and $a$, we have $|w| \le K$ $\LN$-a.e.\@ in $A_{r,\e}(x_0)$. Consequently, it follows from \eqref{H1} that
\[
\frac{1}{\e} \int_{A_{r, \e}(x_0)} W(x, w)\,dx \le \frac{1}{\e} \operatorname*{ess\,sup}_{x \in \Omega} \sup_{|p| \le K} W(x, p) \LN(A_{r, \e}(x_0)) \le C r^{N - 1}.
\]
Next, observe that
\[
\e \int_{A_{r,\e}(x_0)}|\nabla w|^2\,dx \le 2 \e \int_{A_{r,\e}(x_0)}|(1 - \eta) \nabla a + (u - a)\nabla \eta|^2\,dx + 2 \e \int_{A_{r,\e}(x_0)} |\nabla u|^2\,dx.  
\]
The first term on the right-hand side can be estimated directly. Indeed,
\[
\e \int_{A_{r,\e}(x_0)}(1 - \eta)^2 |\nabla a|^2\,dx \le C \e^2 r^{N - 1} \le C \e r^N,
\]
while the bounds on $u$, $a$, and $\nabla \eta$ give
\[
\e \int_{A_{r,\e}(x_0)} |u - a|^2 |\nabla \eta|^2\,dx \le \frac{C}{\e} \LN(A_{r,\e}(x_0)) \le Cr^{N-1}.
\]
Thus, we are left with the term involving $\nabla u$. By a standard covering argument, there exist points $\{x_i\}_{i \in \mathcal I} \subset A_{r, \e}(x_0)$ such that
\[
A_{r, \e}(x_0) \subset \bigcup_{i \in \mathcal{I}} B_{\e/2}(x_i), \qquad \#\mathcal{I} \le C \left(\frac{r}{\e} \right)^{N - 1}.
\]
We remark here that for every $i \in \mathcal{I}$, we have $B_\e(x_i) \subset B_{r + 2\e}(x_0) \Subset \Omega$. Hence, applying \eqref{M-caccioppoli} on $B_{\e/2}(x_i)$, we obtain
\[
\e \int_{B_{\e/2}(x_i)}|\nabla u|^2\,dx \le C\e^{N - 1}.
\]
Summing over the covering balls yields
\[
\e \int_{A_{r,\e}(x_0)}|\nabla u|^2\,dx \le C\left(\frac r\e\right)^{N-1}\e^{N - 1} = C r^{N - 1}.
\]
Combining the previous estimates, we obtain the desired energy bound, and therefore the proof is complete.
\end{proof}

\section{Renormalization}
\label{ren-section}
In this section we record two changes of variables that will be used throughout the sequel. The first is a blow-up at the diffuse length scale, which rescales the interface thickness to order one. The second is a standard renormalization of the order parameter that fixes the two wells at $\pm1$; see, for example, \cite{MR1036589} and Remark 4.3 in \cite{MR4999779}.

Fix $x_0 \in \Omega$ and set $\Omega_\e^{x_0} \coloneqq \e^{-1}(\Omega-x_0)$. For $y \in \Omega_\e^{x_0}$, define
\begin{equation}
\label{blow-up-def}
u_\e^{x_0}(y) \coloneqq u(x_0 + \e y) \qquad \text{ and } \qquad W_\e^{x_0}(y,p) \coloneqq W(x_0+\e y,p).
\end{equation}
If $U \subset \Omega_\e^{x_0}$ is open, a change of variables gives
\[
\F_\e(u; x_0 + \e U) = \e^{N - 1} \G_\e^{x_0}(u_\e^{x_0}; U),
\]
where
\[
\G_\e^{x_0}(w; U) \coloneqq \int_U \left( |\nabla w|^2 + W_\e^{x_0}(y, w) \right)\,dy.
\]
In particular, the blow-up preserves local minimality: $u$ is a local minimizer of $\F_\e$ if and only if $u_\e^{x_0}$ is a local minimizer of $\G_\e^{x_0}$. 

We next renormalize the order parameter. Let $m$ and $d$ be as in \eqref{H5}, and denote by $m_\e^{x_0}$ and $d_\e^{x_0}$ their blow-ups at $x_0$, defined as in \eqref{blow-up-def}. Observe that by \eqref{H2}, $d_\e^{x_0}(y) \ge d_0$. Define
\begin{equation}
\label{renormalized-OP}
v(y) \coloneqq \frac{u_\e^{x_0}(y) - m_\e^{x_0}(y)}{d_\e^{x_0}(y)}
\end{equation}
and
\[
\widetilde{W}_\e^{x_0}(y, s) \coloneqq W_\e^{x_0}(y, m_\e^{x_0}(y)+d_\e^{x_0}(y)s).
\]
Notice that, by the definition of $\widehat{W}$ in \eqref{H5},
\begin{equation}
\label{Wtilde-Wwidehat}
\widetilde{W}_\e^{x_0}(y, s) = \widehat{W}(x_0 + \e y, s).
\end{equation}
In particular, $\widetilde{W}_\e^{x_0}(y, s) = 0$ if and only if $s \in \{-1,1\}$ for $\LN$-a.e.\@ $y \in \Omega_\e^{x_0}$. Since
\[
\nabla u_\e^{x_0} = \nabla m_\e^{x_0} + v \nabla d_\e^{x_0} + d_\e^{x_0}\nabla v,
\]
we define, for every open set $U \subset \Omega_\e^{x_0}$,
\begin{equation}
\label{Jeps-def}
\J_\e^{x_0}(v; U) \coloneqq \int_U \left( \left| \nabla m_\e^{x_0} + v \nabla d_\e^{x_0} + d_\e^{x_0} \nabla v \right|^2 + \widetilde W_\e^{x_0}(y, v) \right)\,dy.
\end{equation}
Then
\[
\G_\e^{x_0}(u_\e^{x_0}; U) = \J_\e^{x_0}(v; U),
\]
and $u_\e^{x_0}$ is a local minimizer of $\G_\e^{x_0}$ if and only if $v$ is a local minimizer of $\J_\e^{x_0}$.

\begin{rmk}
\label{rescaled-H}
The structural assumptions on $W$ are preserved by the renormalization on bounded ranges of the order parameter. Indeed, fix $L > 0$ and set
\[
K_L \coloneqq \|m\|_{L^\infty(\Omega)} + \|d\|_{L^\infty(\Omega)} L.
\]
Then, for all $|s| \le L$ we have that
\[
\left| m_\e^{x_0}(y) + d_\e^{x_0}(y)s \right| \le K_L,
\]
and consequently \eqref{H1} gives
\[
\operatorname*{ess\,sup}_{y \in \Omega_\e^{x_0}} \sup_{|s| \le L} \widetilde{W}_\e^{x_0}(y, s) < \infty.
\]
Moreover,
\[
\partial_s \widetilde{W}_\e^{x_0}(y, s) = d_\e^{x_0}(y) \partial_p W \left( x_0 + \e y, m_\e^{x_0}(y) + d_\e^{x_0}(y) s \right),
\]
and therefore \eqref{H3} yields
\[
\operatorname*{ess\,sup}_{y\in\Omega_\e^{x_0}} \sup_{|s| \le L} \left| \partial_s \widetilde{W}_\e^{x_0}(y, s) \right| < \infty,
\]
uniformly with respect to $\e$ and $x_0$. Furthermore,
\[
\dist \left( m(x) + d(x) s, \mathcal{N}(x) \right) = d(x) \dist(s, \{-1, 1\}),
\]
where $\mathcal{N}(x) = \{a(x), b(x)\}$. Hence, by \eqref{H4}, for every $\lambda > 0$,
\[
\operatorname*{ess\,inf}_{y \in \Omega_\e^{x_0}} \left\{ \inf_{\substack{|s| \le L \\ \dist(s, \{-1, 1\}) \ge \lambda}} \widetilde{W}_\e^{x_0}(y, s) \right\} \ge \gamma_{K_L}(d_0 \lambda) > 0.
\]
Thus the uniform coercivity of $W$ away from the moving wells becomes uniform coercivity of $\widetilde{W}_\e^{x_0}$ away from the fixed wells $\pm 1$. Finally, by \eqref{Wtilde-Wwidehat}, assumption \eqref{H5} transfers directly to the renormalized potential. In particular, for every $t \in (0, \ell)$,
\[
\widetilde{W}_\e^{x_0}(y, -1 + t) \ge c_*t^\delta, \qquad \widetilde{W}_\e^{x_0}(y, 1 - t) \ge c_*t^\delta,
\]
and
\[
\partial_s \widetilde{W}_\e^{x_0}(y, -1 + t) \ge c_*t^{\delta - 1}, \qquad \partial_s \widetilde{W}_\e^{x_0}(y, 1 - t) \le -c_*t^{\delta - 1}
\]
for $\LN$-a.e.\@ $y$. 
\end{rmk}

Without loss of generality, throughout the rest of the paper we assume that $x_0 = 0$ and suppress it from the notation. Additionally, we use $B_r$ to denote $B_r(0)$.

\begin{rmk}
\label{quasimin}
Suppose that $\|u\|_{L^\infty(\Omega)} \le M$, and let $v$ be its renormalization. Since $d_\e$ is uniformly bounded above and away from zero and
\[
\|\nabla m_\e\|_{L^\infty} + \|\nabla d_\e\|_{L^\infty} \le C \e,
\]
the functional $\J_\e$ is uniformly comparable, up to an error of order $\e^2$, with
\[
\mathcal{E}_\e(v; U) \coloneqq \int_U \left( |\nabla v|^2 + \widetilde{W}_\e(y, v) \right)\,dy.
\]
More precisely, there exist $c, C > 0$ such that for every $L > 0$ there exists $C_L > 0$ with the property that for any open set $U \Subset \Omega_{\e}$ and every admissible $v$ satisfying $\|v\|_{L^{\infty}(U)} \le L$,
\[
c \mathcal{E}_\e(v; U) - C_L \e^2 \LN(U) \le \J_\e(v; U) \le C \mathcal{E}_\e(v; U) + C_L \e^2 \LN(U).
\]
Consequently, if $v$ is a local minimizer of $\J_\e$, then, for every admissible competitor $w$, with $w - v \in H^1_0(U)$ and $\|v\|_{L^{\infty}(U)}, \|w\|_{L^{\infty}(U)} \le L$, we have
\[
\mathcal{E}_\e(v; U) \le Q \mathcal{E}_\e(w; U) + C_L \e^2 \LN(U),
\]
for some $Q \ge1$ independent of $\e$. Thus the renormalized order parameter is, up to a lower-order additive error, a quasiminimizer of an energy with fixed wells at $\pm1$. This observation alone, however, does not allow one to apply directly the available density estimates for quasiminimizers. For instance, the result of Farina and Valdinoci in \cite{MR2413100} requires, in addition to quasiminimality, a uniform Lipschitz bound and the pointwise equipartition condition
\[
A(y, \nabla v(y)) \le C \widetilde W_\e(y, v(y))
\]
in the transition region; in the present setting this would amount to an estimate of the form
\[
|\nabla v|^2 \le C \widetilde W_\e(y, v).
\]
We do not know whether such an estimate holds for the renormalized minimizers considered here. 
\end{rmk}

\section{The density estimate}
\label{density-section}
We now prove \Cref{density-statement}. The argument follows the general strategy of Theorem 1 in \cite{MR1310848} and Theorem 10.1 in \cite{MR2099113}, with suitable modifications to account for the error terms introduced by the spatial dependence of the wells. Throughout this section, we assume without loss of generality that $x_0 = 0$ and suppress the dependence on $x_0$ from the notation.

\begin{proof}[Proof of \Cref{density-statement}] The proof is divided into several steps. \\
\textbf{Step 1:} We begin with two reductions. First, it is enough to establish the result for super-level sets. Indeed, in terms of the rescaled variable $v$ defined in \eqref{renormalized-OP}, \eqref{density-assumption} and \eqref{density-conclusion} become
\begin{equation}
\label{v-density-assumption}
\LN (\{ v > \theta\} \cap B_{\kappa}) \ge \mu_0, 
\end{equation}
and
\begin{equation}
\label{v-density-conclusion}
\LN (\{v > \theta\} \cap B_r)\ge c r^N
\end{equation}
for every $r \ge r_0$ such that $B_{r + r_1} \Subset \Omega_{\e}$, respectively. The corresponding estimate for sub-level sets follows by reflection. More precisely, after replacing $u$ by $-u$, $W(x, p)$ by $W(x, -p)$, and redefining $m$ and $d$ accordingly, the renormalized order parameter becomes $-v$, while the structural assumptions \eqref{H1}--\eqref{H5} are preserved. Since $\{v < \theta\} = \{- v > - \theta\}$, the density estimate for the sub-level set follows from the super-level estimate applied for $-v$ at the level $-\theta$.

We now show that it suffices to prove \eqref{v-density-conclusion} for values of $\theta$ close to $-1$. More precisely, suppose that \eqref{v-density-conclusion} holds for some $\theta \in (-1, 1)$, and fix $\theta' \in (\theta, 1)$. Assume that 
\[
\LN (\{v > \theta'\} \cap B_{\kappa}) \ge \mu_0 
\] 
and notice that since $\theta < \theta'$, this implies \eqref{v-density-assumption}. In turn, by \eqref{v-density-conclusion} we have
\begin{align*}
c r^N & \le \LN (\{v > \theta\} \cap B_r) \\ 
& =  \LN (\{v > \theta'\} \cap B_r) + \LN (\{\theta < v \le \theta'\} \cap B_r).
\end{align*}
Since $[\theta, \theta']$ is compactly contained in $(-1,1)$, in view of \eqref{H4} (see also \Cref{rescaled-H}) there exists $\gamma_{\theta,\theta'} > 0$ independent of $\e$ and $y$, such that $\widetilde{W}_{\e}(y, s) \ge \gamma_{\theta, \theta'}$ for every $s \in [\theta, \theta']$ and $\LN$-a.e.\@ $y \in \Omega_{\e}$. Consequently,
\begin{align*}
c r^N & \le \LN (\{v > \theta'\} \cap B_r) + \frac{1}{\gamma_{\theta, \theta'}} \int_{B_r} \widetilde{W}_{\e}(y, v)\,dy \\
& \le \LN (\{v > \theta'\} \cap B_r) + C (r^{N-1} + \e^2 r^N),
\end{align*}
where the last inequality follows from \Cref{EE-statement}, which, after rescaling, gives
\[
\J_\e(v; B_r) \le C \left(r^{N - 1} + \e^2 r^N\right)
\]
for $r \ge 1$ provided that $B_{r + 2} \Subset \Omega_{\e}$. Thus, we assume throughout that $r_0 \ge 1$ and $r_1 \ge 2$. Observe that eventually increasing $r_0$ and decreasing $\e_0$, if necessary, we may ensure that
\[
C (r^{N - 1} + \e^2 r^N) \le \frac{c}{2} r^N.
\]
Hence, we obtain
\[
\LN (\{v > \theta'\} \cap B_r) \ge \frac{c}{2}r^N,
\]
which proves \eqref{v-density-conclusion} at the level $\theta'$. \\
\textbf{Step 2:} Fix $k \in \NN$ such that $B_{(k + 1)T} \Subset \Omega_{\e}$. In view of \eqref{blow-up-def}, \eqref{renormalized-OP}, and the bound $\|u\|_{L^{\infty}(\Omega)} \le M$, we have that
\[
\|v\|_{L^{\infty}(\Omega_{\e})} \le M_* \coloneqq 1 + \frac{M + \|m\|_{L^{\infty}(\Omega)}}{d_0}.
\]
Let $h$ and $C_*$ be as in \Cref{h-lemma-def}, with $M_*$ as above. Let $\Theta > 0$ small and 
$T > 0$ large be given in such a way that
\begin{equation}
\label{theta'}
\theta_* \coloneqq \theta - C_* e^{-\Theta T} \ge \frac{\theta - 1}{2} > -1.
\end{equation}
Finally, setting $\sigma \coloneqq \min\{v,h\}$, we define
\[
\beta \coloneqq \min\{v - \sigma, 1 + \theta_*\}.
\]
Then $\beta \in H^1_0(B_{(k + 1)T})$, and by Sobolev's inequality we obtain that
\begin{align}
\left(\int_{B_{(k + 1)T}} |\beta|^{\frac{2N}{N - 1}}\,dy\right)^{\frac{N - 1}{N}} & \le S \int_{B_{(k + 1)T} \cap \{v - \sigma \le 1 + \theta_*\}} |\beta| |\nabla \beta|\,dy \notag \\
& \le S A \int_{B_{(k + 1)T}} |\nabla \beta|^2\,dy + \frac{S}{A} \int_{B_{(k + 1)T} \cap \{v - \sigma \le 1 + \theta_*\}} \beta^2\,dy,\label{main-ineq-0}
\end{align}
where $A$ is a constant that will be determined later. Next, we have 
\begin{align}
\int_{B_{(k + 1)T}} |\nabla \beta|^2\,dy & \le \frac{1}{d_0^2} \int_{B_{(k + 1)T}} |d_{\e} \nabla (v - \sigma)|^2\,dy \notag \\
& = \frac{1}{d_0^2} \int_{B_{(k + 1)T}} |\nabla (d_{\e} (v - \sigma)) - (v - \sigma) \nabla d_{\e}|^2\,dy \notag \\
& \le \frac{2}{d_0^2} \int_{B_{(k + 1)T}} |\nabla (d_{\e} (v - \sigma))|^2 + (v - \sigma)^2 |\nabla d_{\e}|^2\,dy \notag \\
& \le \frac{2}{d_0^2} \int_{B_{(k + 1)T}} |\nabla(d_{\e} (v - \sigma))|^2\,dy + \Lambda \e^2 [{(k + 1)T}]^N, \label{grad-beta}
\end{align}
where $\Lambda = \Lambda(N, M, d_0, a, b)$. Moreover, direct computations show that 
\begin{multline}
\label{bring-back-m}
\int_{B_{(k + 1)T}} |\nabla(d_{\e} (v - \sigma))|^2\,dy = \int_{B_{(k + 1)T}} |\nabla m_{\e} + \nabla(d_{\e} v)|^2 - |\nabla m_{\e} + \nabla(d_{\e} \sigma)|^2\,dy \\ - 2 \int_{B_{(k + 1)T}}(\nabla m_{\e} + \nabla (d_{\e}\sigma)) \cdot \nabla(d_{\e}(v - \sigma))\,dy.
\end{multline}
Observe that by the minimality of $v$, 
\begin{equation}
\label{v-min-ineq}
\int_{B_{(k + 1)T}} |\nabla m_{\e} + \nabla(d_{\e} v)|^2 - |\nabla m_{\e} + \nabla(d_{\e} \sigma)|^2\,dy \le \int_{B_{(k + 1)T}} \widetilde{W}_{\e}(y, \sigma) - \widetilde{W}_{\e}(y, v)\,dy,
\end{equation}
while, since $d_{\e}(v - h)_+ = d_{\e}(v - \sigma) \in H^1_0(B_{(k + 1)T})$, an application of the divergence theorem yields
\begin{align}
\int_{B_{(k + 1)T}}(\nabla m_{\e} + \nabla (d_{\e}\sigma)) \cdot \nabla(d_{\e}(v - \sigma))\,dy & = \int_{B_{(k + 1)T}}(\nabla m_{\e} + \nabla (d_{\e}h)) \cdot \nabla(d_{\e}(v - h)_+)\,dy \notag \\
& = \int_{B_{(k + 1)T}} - d_{\e}(v - h)_+ (\Delta m_{\e} + \Delta(d_{\e} h))\,dy. \label{sigma-ibp}
\end{align}
Using the fact that 
\[
\|\Delta m_{\e}\|_{L^{\infty}} + \|\Delta d_{\e}\|_{L^{\infty}} \le C(a, b)\e^2,
\]
eventually replacing $\Lambda$ with a larger constant (possibly depending on $A$), setting $C_1 \coloneqq 2S/d_0^2$, and combining the estimates in \eqref{main-ineq-0}, \eqref{grad-beta}, \eqref{bring-back-m}, \eqref{v-min-ineq}, and \eqref{sigma-ibp}, one readily obtains that
\begin{align}
\label{main-ineq}
\left(\int_{B_{(k + 1)T}} |\beta|^{\frac{2N}{N - 1}}\,dy\right)^{\frac{N - 1}{N}} & \le C_1 A \int_{B_{(k + 1)T}} \widetilde{W}_{\e}(y, \sigma) - \widetilde{W}_{\e}(y, v)\,dy \notag \\ 
& \qquad + 2C_1A \int_{B_{(k + 1)T} \cap \{v > h\}} d_{\e}(v - h)(2 \nabla d_{\e} \cdot \nabla h + d_{\e} \Delta h)\,dy \notag \\ 
& \qquad + \frac{S}{A} \int_{B_{(k + 1)T} \cap \{v - \sigma \le 1 + \theta_*\}} (v - \sigma)^2\,dy + \Lambda \e^2[{(k + 1)T}]^N.
\end{align}
\textbf{Step 3:} We start by estimating the left-hand side of \eqref{main-ineq}. Using \eqref{theta'} and \Cref{h-lemma-def}, we obtain
\begin{align}
\left(\int_{B_{(k + 1)T}} |\beta|^{\frac{2N}{N - 1}}\,dy\right)^{\frac{N - 1}{N}} 
& \ge \left(\int_{B_{kT} \cap \{v > \theta\}} |\beta|^{\frac{2N}{N - 1}}\,dy\right)^{\frac{N - 1}{N}} \notag \\
& \ge \left(\frac{1 + \theta}{2}\right)^{2}  \LN(B_{kT} \cap \{v > \theta\})^{\frac{N - 1}{N}}. \label{LHS-density-estimate}
\end{align}
Indeed, if $y \in B_{kT} \cap \{v > \theta\}$, then
\[
v - h > 1 + \theta - C_*e^{-\Theta T} = 1 + \theta_*,
\]
and hence $\beta = 1 + \theta_* \ge (1 + \theta)/2$. 

Next, we show that the contribution in $\{v \le \theta\}$ coming from the integrals on the right-hand side of \eqref{main-ineq} can be absorbed by the negative contribution of the potential term. By Step 1, we may assume that $\theta$ is sufficiently close to $-1$ so that $\theta < -1 + \ell$. Moreover, all the terms under consideration vanish unless $v > h$, since otherwise $\sigma = v$. We may therefore restrict ourselves to $B_{(k + 1)T} \cap \{h < v \le \theta\}$. In particular, since $-1 \le h < v \le \theta$, by \eqref{H5} we obtain that
\begin{align}
\widetilde{W}_{\e}(y, v) - \widetilde{W}_{\e}(y, h) = \int_h^v \partial_s \widetilde{W}_{\e}(y, s)\,ds & \ge c_* \int_h^v (s + 1)^{\delta - 1}\,ds \notag \\ 
& \ge  c_* \int_h^v (s + 1)\,ds \notag \\ 
& = c_*(h+1)(v-h) + \frac{c_*}{2}(v-h)^2. \label{growth}
\end{align}
In particular,
\begin{equation}
\label{growth-consequence1}
(h + 1)(v - h) \le \frac{1}{c_*} (\widetilde{W}_{\e}(y, v) - \widetilde{W}_{\e}(y, h))
\end{equation}
and
\begin{equation}
\label{growth-consequence2}
(v - h)^2 \le \frac{2}{c_*}(\widetilde{W}_{\e}(y, v) - \widetilde{W}_{\e}(y, h)).
\end{equation}
We now estimate the second and third integrals on the right-hand side of \eqref{main-ineq}. Using the uniform bounds on $d_{\e}$ and $\nabla d_{\e}$ and \Cref{h-lemma-def}, we obtain
\begin{align*}
|d_{\e}(v - h)(2\nabla d_{\e} \cdot \nabla h + d_{\e} \Delta h)| & \le C(v - h)(|\nabla h| + |D^2h|) \\ 
& \le CC_*\Theta (v - h)(h + 1).
\end{align*}
Hence, by \eqref{growth-consequence1},
\begin{equation}
\label{growth-consequence3}
|d_{\e}(v - h) (2 \nabla d_{\e} \cdot \nabla h + d_{\e} \Delta h)| \le C \Theta (\widetilde{W}_{\e}(y, v) - \widetilde{W}_{\e}(y, h))
\end{equation}
on $\{h < v \le \theta\}$. Similarly, by \eqref{growth-consequence2}, it follows that
\begin{equation}
\label{growth-consequence4}
\int_{B_{(k + 1)T} \cap \{v - \sigma \le 1 + \theta_*\} \cap \{v \le \theta\}} (v - \sigma)^2\,dy \le \frac{2}{c_*} \int_{B_{(k + 1)T} \cap \{h < v \le \theta\}} \widetilde{W}_{\e}(y, v) - \widetilde{W}_{\e}(y, h)\,dy.
\end{equation}
Recalling that $\sigma = h$ in $\{h < v \le \theta\}$, by \eqref{growth-consequence3} and \eqref{growth-consequence4} we conclude that the contribution on this set from the terms on the right-hand side of \eqref{main-ineq} is bounded above by
\[
\left( -C_1 A + C A \Theta + \frac{C}{A} \right) \int_{B_{(k + 1)T} \cap \{h < v \le \theta\}} \widetilde{W}_{\e}(y, v) - \widetilde{W}_{\e}(y, h)\,dy.
\]
By first choosing $A$ sufficiently large and then $\Theta$ sufficiently small, this quantity is nonpositive.

Finally, we estimate the contribution in $\{v > \theta\}$. Set
\[
V(r) \coloneqq \LN(B_r \cap \{v > \theta\}).
\]
We split this region into $\{v > \theta\} \cap (B_{(k + 1)T} \setminus B_{kT})$ and $\{v > \theta\} \cap B_{kT}$. In the first region, all the functions involved are uniformly bounded. Hence, the contribution of the integrals on the right-hand side of \eqref{main-ineq} in this region is controlled by
\[
C \LN ( \{v > \theta\} \cap (B_{(k + 1)T} \setminus B_{kT})) = C(V((k + 1)T) - V(kT)).
\]
We now consider the contribution in $\{v > \theta\} \cap B_{kT}$. First, recall that by \Cref{h-lemma-def}, $h + 1 \le C_*e^{-\Theta T}$ in $B_{kT}$. Therefore, by \eqref{theta'},
\[
\{v - \sigma \le 1 + \theta_*\} \cap B_{kT} \subset \{v \le \theta\} \cap B_{kT}.
\]
Indeed, if $v \le h$, then $v \le -1 + C_*e^{- \Theta T} \le \theta$, while if $v > h$, then $\sigma = h$, and $v - h \le 1 + \theta_*$ implies
\[
v \le h + 1 + \theta_* \le C_*e^{-\Theta T} + \theta_* = \theta.
\]
Consequently, the sets $B_{kT} \cap \{v > \theta\}$ and $B_{kT} \cap \{v - \sigma \le 1 + \theta_*\}$ are disjoint, and therefore the third integral on the right-hand side of \eqref{main-ineq} does not contribute in $B_{kT} \cap \{v > \theta\}$.

We next claim that
\[
\widetilde{W}_{\e}(y,-1 + s) \le C s
\]
for $\LN$-a.e.\@ $y \in \Omega_{\e}$ and for all $s > 0$ sufficiently small, where the constant $C$ is independent of $\e$ and $y$. Indeed, by \eqref{H3}, $\partial_s \widetilde{W}_{\e}$ is uniformly bounded on bounded sets. Since $\widetilde{W}_{\e}(y, -1) = 0$, we have
\[
\widetilde{W}_{\e}(y,-1 + s) = \int_{-1}^{-1 + s} \partial_s \widetilde{W}_{\e}(y, p)\,dp \le Cs.
\]
Increasing $T$, if necessary, we may assume that $h + 1$ is sufficiently small in $B_{kT}$. Hence,
\[
\widetilde{W}_{\e}(y, h) \le C(h + 1) 
\]
for $\LN$-a.e.\@ $y$ in $B_{kT}$. Moreover, using the uniform bounds on $v$, $h$, $d_{\e}$, and $\nabla d_{\e}$, we have
\[
|d_{\e} (v - h)( 2\nabla d_{\e} \cdot \nabla h + d_{\e}\Delta h)| \le C (|\nabla h| + |D^2h|).
\]
Therefore, using \Cref{h-lemma-def} and decomposing $B_{kT}$ into the annuli $B_{jT} \setminus B_{(j-1)T}$, we obtain that the contribution in $\{v > \theta\} \cap B_{kT}$ is bounded by
\begin{align*}
C \int_{B_{kT} \cap \{v > \theta\}}( h + 1 + |\nabla h| + |D^2h| )\,dy & \le C \sum_{j = 1}^k e^{-\Theta T(k + 1 - j)} \LN ( \{v > \theta\} \cap (B_{jT} \setminus B_{(j - 1)T})) \\
& = C \sum_{j = 1}^k e^{-\Theta T(k + 1 - j)} ( V(jT) - V((j - 1)T)).
\end{align*}
Combining the previous estimates with \eqref{main-ineq} and \eqref{LHS-density-estimate} and modifying the constants without renaming them, we obtain that
\begin{align*}
C V(kT)^{\frac{N - 1}{N}} \le \sum_{j = 1}^k e^{-\Theta T(k + 1 - j)} & ( V(jT) - V((j - 1)T)) \\ & + V((k + 1)T) - V(kT) + \Lambda \e^2[(k + 1)T]^N.
\end{align*}
Observe that by defining 
\[
a_j \coloneqq V(jT) - V((j - 1)T), \qquad S_k \coloneqq \sum_{j = 1}^k a_j = V(kT), 
\qquad \text{ and } \qquad \gamma  \coloneqq e^{- \Theta T},
\]
the previous inequality takes the form
\[
C S_k^{\frac{N - 1}{N}} \le a_{k + 1} + \sum_{j = 1}^k \gamma^{k + 1 - j}a_j + \e^2\Lambda[(k + 1)T]^N.
\]
This is precisely the inequality in \eqref{induction-assumption}. We choose $T \ge \kappa$ so that by \eqref{v-density-assumption},
\[
a_1 = V(T) \ge V(\kappa) \ge \mu_0.
\]
Moreover, for all the values of $k$ under consideration, we have that $\e kT \le \operatorname{diam}(\Omega)$. Hence, \Cref{induction-lemma} gives
\[
V(kT) = S_k \ge ck^N.
\]
\textbf{Step 4:} We conclude by passing from the estimate at the discrete radii $kT$ to arbitrary radii. Up to increasing $r_0$ and $r_1$, we may assume that $r_0, r_1 \ge T$. Let $r \ge r_0$ be such that $B_{r + r_1} \Subset \Omega_{\e}$, and choose $k \in \NN$ such that $kT \le r < (k + 1)T$. In particular, we have that 
\[
B_{(k + 1)T} \subset B_{r + r_1} \Subset \Omega_{\e},
\]
and therefore we are in a position to apply the estimate established in the previous step to this choice of $k$. Moreover, since $r \ge r_0 \ge T$, we have $k \ge 1$, and therefore $r < (k + 1)T \le 2kT$. Recalling that $V$ is nondecreasing, we conclude that
\[
\LN(B_r \cap \{v > \theta\}) = V(r) \ge V(kT) \ge c k^N \ge \frac{c}{(2T)^N} r^N.
\]
Since all the constants involved depend only on $N$, $\theta$, $\kappa$, $\mu_0$, $M$, $\Omega$, and the structural constants in \eqref{H1}--\eqref{H5}, after possibly decreasing $c$ without renaming it, we obtain
\[
\LN(B_r \cap \{v > \theta\}) \ge c r^N,
\]
as desired.
\end{proof}

\begin{rmk}
\label{convexity-remark}
We point out that the proof above does not require the additional assumption that the derivative of the potential is monotone near the wells in the quadratic case. We explain below the role of the assumption in classical proofs of density estimates and how a slight adjustment in the argument can be used to avoid this requirement. Throughout this remark, following the notation of \Cref{CC-thm}, we denote by $W$ a potential with fixed wells at $\pm 1$. In the setting of our proof, $W$ thus corresponds to $\widetilde{W}_\e$. Near the lower well, both arguments use an exponential barrier $h$ satisfying a bound of the form $|\nabla h| + |D^2h| \le C\Theta(h+1)$. Using the lower bound in \eqref{H5}, $h + 1$ can in turn be estimated in terms of $\partial_s W(x, h)$. This leads to a term of the form
\[
\partial_s W(x, h)(v - h).
\]
In \cite{MR1310848}, the monotonicity of $\partial_s W(x,\cdot)$ is used precisely to obtain
\[
(v - h) \partial_s W(x, h) \le \int_h^v \partial_s W(x, s)\,ds = W(x, v) - W(x, h),
\]
and hence to absorb the barrier term into the negative contribution of the difference of the potentials. The same argument is used by Valdinoci in the proof of the quadratic case, see in particular the estimate following equation \emph{(13.30)} in \cite{MR2099113}. Our proof avoids this intermediate comparison with $\partial_s W(x, h)$. Indeed, reasoning as in \eqref{growth} we see that the lower bound on the derivative itself gives directly
\[
W(x, v) - W(x, h) \ge c_*(h + 1)(v - h) + \frac{c_*}{2}(v - h)^2.
\]
Since the barrier contribution is bounded directly by a constant multiple of $\Theta (h + 1)(v - h)$, it can therefore be absorbed into the potential term without passing through the quantity $\partial_s W(x, h)(v - h)$. 

Additionally, in \cite{MR1310848} and \cite{MR2099113}, the monotonicity of the derivative is also used to obtain the linear upper bound
\[
W(x,-1 + s) \le Cs
\]
near the well. In our setting this estimate follows directly from \eqref{H3}, which gives a uniform $L^\infty$ bound for $\partial_s \widetilde{W}_\e$ on bounded ranges of the order parameter; this is a stronger control near the wells than what is assumed in the cited works. 

Relaxing the convexity assumption allows us to include in our analysis potentials with quadratic behavior near the wells but oscillatory curvature. A simple example, written in the rescaled variables, is given by
\[
\widehat{W}(x,s) \coloneqq G(1 - s^2),
\]
where
\[
G(r) \coloneqq
\begin{cases}
2r^2 + \dfrac{r^3}{1 + r^2} \sin\left(\dfrac{1}{r}\right) & \text{ if } r \neq 0,\\[6pt]
0 & \text{ if } r = 0.
\end{cases}
\]
Indeed, $G(r)$ is comparable to $r^2$ near $r=0$, while its curvature oscillates arbitrarily close to the wells. In particular, $\widehat{W}$ is not convex in any neighborhood of either well.
\end{rmk}

\section{Consequences of the density estimates}
\label{consequences-section}
We conclude by deriving some consequences of \Cref{density-statement}. We begin by recalling that, under the assumptions of \Cref{density-statement}, $u$ satisfies
\[
\Delta u = \frac{1}{2\e^2} \partial_p W(\cdot, u)
\]
in the sense of distributions. Since the right-hand side belongs to $L^\infty(\Omega)$ by \eqref{H3} and the boundedness of $u$, by interior elliptic regularity (see, for example, Chapter 9 in \cite{MR737190}), $u \in W^{2,q}_{\loc}(\Omega)$ for every $1 \le q < \infty$. In particular, $u$ admits a representative in $C^{1,\alpha}_{\loc}(\Omega)$ for every $\alpha \in (0,1)$. In what follows, we identify $u$ with this representative. We also work with continuous representatives of $a$ and $b$.

\begin{cor}
\label{two-phase-density-cor}
Under the assumptions of \Cref{density-statement}, fix $\theta_0 \in [0, 1)$. Then there exist positive constants $c$, $r_0$, $r_1$, and $\e_0$, depending only on $N$, $\theta_0$, $M$, $\Omega$, and the structural constants in \eqref{H1}--\eqref{H5}, such that the following holds for every $0 < \e \le \e_0$. Assume that $x_0 \in \Omega$ satisfies
\[
|u(x_0) - m(x_0)| \le d(x_0) \theta_0.
\]
Then
\begin{equation}
\label{two-phase-density}
\LN (B_r(x_0) \cap \{u > m + \theta_0 d\}) \ge cr^N \qquad \text{ and } \qquad \LN (B_r(x_0) \cap \{u < m - \theta_0 d\}) \ge cr^N
\end{equation}
for every $r \ge r_0\e$ such that $B_{r + r_1 \e}(x_0) \Subset \Omega$.
\end{cor}

\begin{proof}
Without loss of generality, assume that $x_0 = 0$ and suppress the dependence on $x_0$ from the notation. Set $\theta_1 \coloneqq (1 + \theta_0)/2$. Since $u$ is a local minimizer, in the rescaled variables it satisfies
\[
\Delta u_\e = \frac{1}{2}\partial_pW(\e\,\cdot, u_\e).
\]
In view of the uniform bound on $u$ and \eqref{H3}, it follows from \Cref{interior-gradient-estimate} that $\|\nabla u_\e\|_{L^\infty(B_1)} \le C$, provided that $B_2 \Subset \Omega_\e$. Let $v$ be given as in \eqref{renormalized-OP}. Then, eventually replacing $C$ with a larger constant, the bounds on $m_\e$, $d_\e$ imply that
\[
\|\nabla v\|_{L^\infty(B_1)} \le C.
\]
Since by assumption we have that $|v(0)| \le \theta_0 < \theta_1$, there exists $\kappa \in (0, 1)$, independent of $\e$, such that $B_{\kappa} \subset \{-\theta_1 < v < \theta_1\}$. Thus, setting $\mu_0 \coloneqq \LN(B_\kappa)$, an application of \Cref{density-statement} yields the existence of positive constants $c$, $r_0$, $r_1$, and $\e_0$ such that
\[
\LN(B_R \cap \{v > -\theta_1\}) \ge cR^N
\]
for every $\e \le \e_0$ and every $R \ge r_0$ such that $B_{R + r_1} \Subset \Omega_\e$. We now prove the first estimate in \eqref{two-phase-density}. Arguing as
in Step 1 of the proof of \Cref{density-statement}, we obtain
\[
\LN(B_R \cap \{-\theta_1 < v \le \theta_0\}) \le CR^{N-1}.
\]
Consequently,
\begin{align*}
\LN(B_R \cap \{v > \theta_0\}) & \ge \LN(B_R \cap \{v > -\theta_1\}) - \LN(B_R \cap \{-\theta_1 < v \le \theta_0\}) \\ &\ge cR^N-CR^{N-1} \ge \frac{c}{2}R^N,
\end{align*}
provided that $r_0$ is sufficiently large. The second estimate follows in the same way by applying the sub-level version of \Cref{density-statement} at the level $\theta_1$; we omit the details. Finally, taking $R = r/\e$ and returning to the original variables gives the desired conclusion.
\end{proof}

\begin{prop}
\label{transition-region-cor}
Under the assumptions of \Cref{density-statement}, fix $\theta_0 \in [0, 1)$ and
\[
0 < \lambda < d_0(1 - \theta_0).
\]
Then there exist positive constants $c$, $C$, $r_0$, $r_1$, and $\e_0$, depending only on $N$, $\theta_0$, $\lambda$, $M$, $\Omega$, and the structural constants in \eqref{H1}--\eqref{H5}, such that the following holds for every $0 < \e \le \e_0$. Assume that $x_0 \in \Omega$ satisfies
\[
|u(x_0) - m(x_0)| \le d(x_0) \theta_0.
\]
Then
\begin{equation}
\label{transition-region-estimate}
c \e r^{N-1} \le \LN(B_r(x_0) \cap \{\dist(u, \mathcal{N}) > \lambda\}) \le C \e r^{N - 1}
\end{equation}
for every $r \ge r_0 \e$ such that $B_{r + r_1 \e}(x_0) \Subset \Omega$.
\end{prop}

\begin{proof}
Without loss of generality, assume that $x_0 = 0$ and suppress the dependence on $x_0$ from the notation. Set
\[
\theta \coloneqq \frac{1}{2} \left(1 + \theta_0 - \frac{\lambda}{d_0}\right).
\]
By the assumption on $\lambda$, we have that $\theta_0 < \theta < 1$. For $R > 0$, let
\[
E_R \coloneqq B_R \cap \left\{\dist(v, \{\pm 1\}) > \frac{\lambda}{d_{\e}}\right\}.
\]
We first prove the upper bound. Since $|u| \le M$, assumption \eqref{H4} gives
\[
\widetilde{W}_\e(y, v(y)) = W(\e y, u(\e y)) \ge \gamma_M(\lambda)
\]
for $\LN$-a.e.\@ $y \in E_R$. Therefore, after possibly decreasing $\e_0$ so that $\e_0 \operatorname{diam}\Omega \le 1$, by \Cref{EE-statement} we have
\[
\gamma_M(\lambda) \LN(E_R) \le \int_{E_R} \widetilde{W}_\e(y, v)\,dy \le \J_\e(v; B_R) \le CR^{N - 1},
\]
and hence $\LN(E_R) \le CR^{N - 1}$. Returning to the original variables gives the upper bound in \eqref{transition-region-estimate}.

We now prove the lower bound. The argument presented below is adapted from Lemma 10.3 in \cite{MR2099113}. Define
\[
v_\theta \coloneqq \max\{-\theta, \min\{v, \theta\}\},
\]
and observe that by the coarea formula, we have
\begin{equation}
\label{transition-coarea}
\int_{B_R\cap\{|v|<\theta\}}|\nabla v|\,dy = \int_{B_R}|\nabla v_\theta|\,dy = \int_{-\theta}^{\theta} P(\{v_\theta < t\}; B_R)\,dt. 
\end{equation}
Moreover, since by assumption we have that $|v(0)| \le \theta_0 < \theta$, by \Cref{two-phase-density-cor}, after possibly increasing
$r_0$ and $r_1$ and decreasing $\e_0$, we have
\begin{equation}
\label{transition-two-phase-density}
\LN(B_R\cap\{v>\theta\})\ge cR^N, \qquad \LN(B_R\cap\{v<-\theta\})\ge cR^N
\end{equation}
for every $R \ge r_0$ such that $B_{R + r_1} \Subset \Omega_\e$. In particular, for every $t \in (-\theta, \theta)$,
\[
B_R \cap \{v < - \theta\} \subset B_R \cap\{v_\theta < t\},
\]
while
\[
B_R \cap \{v > \theta\} \subset B_R \cap \{v_\theta \ge t\}.
\]
It follows from \eqref{transition-two-phase-density} and the relative isoperimetric inequality that, for $\mathcal{L}^1$-a.e.\@ $t \in (- \theta, \theta)$,
\begin{align*}
P(\{v_\theta < t\}; B_R) & \ge c \min\{\LN(B_R \cap \{v_\theta < t\}), \LN(B_R \cap \{v_\theta \ge t\})\}^{\frac{N - 1}{N}} \\
& \ge c \min\{\LN(B_R \cap \{v < - \theta\}), \LN(B_R \cap \{v > \theta\})\}^{\frac{N - 1}{N}} \\
& \ge cR^{N - 1}.
\end{align*}
Hence, by \eqref{transition-coarea},
\begin{equation}
\label{transition-gradient-lower}
\int_{B_R\cap\{|v|<\theta\}}|\nabla v|\,dy \ge cR^{N-1}.
\end{equation}
On the other hand, reasoning as in \Cref{quasimin}, it follows from \Cref{EE-statement} that
\[
\int_{B_R} |\nabla v|^2\,dy \le C \J_\e(v; B_R) + C \e^2 R^N \le C R^{N - 1}.
\]
Therefore, by the Cauchy--Schwarz inequality and \eqref{transition-gradient-lower},
\[
cR^{N - 1} \le \int_{B_R \cap \{|v| < \theta\}} |\nabla v|\,dy \le C R^{\frac{N - 1}{2}} \LN(B_R \cap \{|v| < \theta\})^{1/2}.
\]
Consequently,
\begin{equation}
\label{central-transition-lower}
\LN(B_R\cap\{|v|<\theta\}) \ge cR^{N-1}.
\end{equation}
Finally, if $|v(y)| < \theta$, then
\[
d_{\e}(y) \dist(v(y), \{-1, 1\}) > d_0(1 - \theta) > \lambda.
\]
Thus $B_R \cap \{|v| < \theta\} \subset E_R$, and \eqref{central-transition-lower} yields
\[
\LN(E_R) \ge cR^{N - 1}.
\]
Returning to the original variables gives the lower bound in \eqref{transition-region-estimate}. This concludes the proof.
\end{proof}

We conclude this section by proving the local uniform convergence of intermediate level sets to the limiting interface. This extends Theorem 2 of Caffarelli and C\'ordoba (see \cite{MR1310848}) to the case of spatially dependent wells. Recall from \eqref{H5} that
\begin{equation}
\label{H5-recall}
m(x) \coloneqq \frac{a(x) + b(x)}{2} \qquad \text{ and } \qquad d(x) \coloneqq \frac{b(x) - a(x)}{2}.
\end{equation}

We also recall that, given a measurable set $E \subset \RR^N$, the set of points of density one of $E$ is defined by
\begin{equation}
\label{density1}
E^{(1)} \coloneqq \left\{x \in \RR^N : \lim_{r \to 0^+} \frac{\LN(E \cap B_r(x))}{\LN(B_r(x))} = 1 \right\}.
\end{equation}
By the Lebesgue density theorem (see Theorem 1.35 in \cite{EG}), we have $\LN(E \Delta E^{(1)}) = 0$. Hence, up to modifying $E$ on a set of measure zero, we may assume that $E = E^{(1)}$. With this choice of representative, if $\LN(E \cap B_r(x)) = 0$, then $E \cap B_r(x) = \varnothing$, while if $\LN(B_r(x) \setminus E) = 0$, then $B_r(x) \subset E$. Indeed, in the former case every point of $B_r(x)$ is a point of density zero of $E$, and in the latter case every point of $B_r(x)$ is a point of density one of $E$. In particular, since every ball centered at a point of $\partial E$ intersects both $E$ and its complement, we have
\[
0 < \LN(E \cap B_r(x)) < \LN(B_r(x))
\]
for every $x \in \partial E$ and every $r > 0$.

\begin{prop} 
\label{uniform-convergence-prop}
Let $N \ge 2$, let $\Omega \subset \RR^N$ be open and bounded, and assume that $W$ satisfies \eqref{H1}--\eqref{H5}. Let $\e_j \to 0^+$ and let $u_j \in H^1_{\loc}(\Omega)$ be local minimizers of $\F_{\e_j}$, defined as in \eqref{Feps-def}, satisfying 
\[
\sup_{j \in \NN} \|u_j\|_{L^{\infty}(\Omega)} \le M.
\] 
Suppose that $u_j \to a \chi_{\Omega \setminus E} + b \chi_{E}$ in $L^1_{\loc}(\Omega)$, where $E \subset \Omega$ is measurable. For $\theta \in (-1, 1)$, set $S_{\theta}(u_j) \coloneqq \{u_j = m + \theta d\}$. Then, for every compact set $K \subset \Omega$, every $\theta_0 \in [0, 1)$, and every $\eta > 0$, there exists $j_0 \in \NN$ such that, for all $j \ge j_0$ we have 
\begin{equation}
\label{inclusion1}
\{|u_j - m| \le \theta_0 d\} \cap K \subset \{x \in \Omega : \dist(x, \partial E \cap \Omega) < \eta\}.
\end{equation}
Moreover, if we work with a representative of $E$ for which
\begin{equation}
\label{E-representative}
0 < \LN(E \cap B_r(x)) < \LN (B_r(x))
\end{equation}
for every $x \in \partial E \cap \Omega$ and every $B_r(x) \subset \Omega$, then
\begin{equation}
\label{inclusion2}
\partial E \cap K \subset \{x \in \Omega : \dist(x, S_{\theta}(u_j)) < \eta\} \qquad \text{ for all } \theta \in [- \theta_0, \theta_0].
\end{equation}
In particular, if $E$ satisfies \eqref{E-representative}, the intermediate level sets converge locally to $\partial E \cap \Omega$ in the Hausdorff sense, uniformly with respect to $\theta$ in compact subsets of $(-1, 1)$.
\end{prop}
\begin{proof}
Let $K, \theta_0$, and $\eta$ be given as in the statement and set $u \coloneqq a \chi_{\Omega \setminus E} + b \chi_{E}$. We divide the proof into two steps. \\
\textbf{Step 1:} Arguing by contradiction, suppose that (possibly extracting a subsequence, which we do not relabel) there are points $x_j \in K$ such that
\[
|u_j(x_j) - m(x_j)| \le \theta_0 d(x_j) \qquad \text{ and } \qquad \dist(x_j, \partial E \cap \Omega) \ge \eta
\]
for all $j \in \NN$. Since $K$ is compact, up to the extraction of a further subsequence, we may also assume that $x_j \to x \in K$. Necessarily, $x \notin \partial E \cap \Omega$, since otherwise $\dist(x_j, \partial E \cap \Omega) \le |x_j - x| \to 0$. In particular, since $x \in \Omega \setminus \partial E$, we can choose $r>0$
such that $B_{2r}(x) \Subset \Omega$ and either $B_{2r}(x) \subset E$ or $B_{2r}(x) \subset \Omega \setminus E$. Assume first that $B_{2r}(x) \subset \Omega \setminus E$, so that $u = a$ almost everywhere in $B_{2r}(x)$. By \Cref{two-phase-density-cor}, for all sufficiently large $j$,
\[
\LN(B_r(x_j) \cap \{u_j > m + \theta_0 d\}) \ge c r^N,
\]
where $c > 0$ is independent of $j$. Indeed, since $r$ is fixed, $x_j \to x$, and $\e_j \to 0$, the conditions $r \ge r_0 \e_j$ and $B_{r + r_1 \e_j}(x_j) \Subset \Omega$ hold for all sufficiently large $j$. To conclude, observe that $B_r(x_j) \subset B_{2r}(x)$ for large $j$ and that moreover, on $\{u_j > m + \theta_0 d\}$ we have
\[
u_j - a > (1 + \theta_0) d \ge d_0(1 + \theta_0).
\]
Consequently,
\[
\int_{B_{2r}(x)} |u_j - u|\,dy \ge \int_{B_r(x_j) \cap \{u_j > m + \theta_0 d\}} |u_j - a|\,dy \ge d_0(1 + \theta_0) c r^N,
\]
contradicting the convergence in $L^1_{\loc}(\Omega)$. If instead $B_{2r}(x) \subset E$, then $u = b$ almost everywhere in this ball. In this case, \Cref{two-phase-density-cor} gives
\[
\LN(B_r(x_j) \cap \{u_j < m - \theta_0 d\}) \ge c r^N.
\]
Since $b - u_j > (1 + \theta_0)d$ on this set, the same argument gives a contradiction. This proves \eqref{inclusion1}. \\
\textbf{Step 2:} Assume now that \eqref{E-representative} holds. Arguing by contradiction, suppose that (possibly extracting a subsequence, which we do not relabel) there are points $x_j \in \partial E \cap K$ and numbers $\theta_j \in [- \theta_0, \theta_0]$ such that
\[
\dist(x_j, S_{\theta_j}(u_j)) \ge \eta
\]
for all $j \in \NN$. Since $\partial E \cap K$ is compact, up to the extraction of a further subsequence, we may assume that $x_j \to x \in \partial E \cap K$. Choose $r \in (0, \eta/2)$ such that $B_r(x) \Subset \Omega$. By \eqref{E-representative}, we have
\[
\LN(E \cap B_r(x)) > 0 \qquad \text{ and } \qquad \LN(B_r(x) \setminus E) > 0.
\]
We claim that, for all sufficiently large $j$, there are points $y_j^+, y_j^- \in B_r(x)$ such that
\[
u_j(y_j^+) > m(y_j^+) + \theta_0 d(y_j^+) \qquad \text{ and } \qquad u_j(y_j^-) < m(y_j^-) - \theta_0 d(y_j^-).
\]
Indeed, if for infinitely many $j$ we have $u_j(y) \leq m(y) + \theta_0 d(y)$ for all $y \in B_r(x)$,
then, by \eqref{H2} and \eqref{H5-recall}, for those indices,
\[
b(y) - u_j(y) \ge (1 - \theta_0)d(y) \geq d_0(1 - \theta_0) \qquad \text{ for all } y \in B_r(x).
\]
Consequently,
\[
\int_{B_r(x)} |u_j - u|\,dy \ge \int_{E \cap B_r(x)} |u_j - b|\,dy \ge d_0(1 - \theta_0) \LN(E \cap B_r(x)) > 0,
\]
contradicting the convergence in $L^1_{\loc}(\Omega)$. Similarly, if $u_j(y) \ge m(y) - \theta_0d(y)$ for all $y \in B_r(x)$ and for infinitely many $j$, then
\[
\int_{B_r(x)} |u_j - u|\,dy \ge \int_{B_r(x) \setminus E} |u_j - a|\,dy \ge d_0(1 - \theta_0) \LN(B_r(x) \setminus E) > 0,
\]
which gives the same contradiction. Since $(u_j - m)/d$ is continuous (and $B_r(x)$ is convex), the intermediate value theorem applied to the segment joining $y_j^-$ to $y_j^+$ gives the existence of a point $z_j \in B_r(x)$ such that
\[
u_j(z_j) = m(z_j) + \theta_j d(z_j).
\]
Consequently, for all sufficiently large $j$,
\[
\dist(x_j, S_{\theta_j}(u_j)) \le |x_j - z_j| \le |x_j - x| + |x - z_j| < 2r < \eta.
\]
This yields a contradiction, thus proving \eqref{inclusion2}. This completes the proof.
\end{proof}

\section*{Acknowledgements}
The second author was supported in part by a grant of access to OpenAI models through the ChatGPT for Academic Researchers program and by the Simons Foundation: Travel Support for Mathematicians.

\bibliographystyle{siam}
\bibliography{References}

@article {MR1310848,
    AUTHOR = {Caffarelli, Luis A. and C\'ordoba, Antonio},
     TITLE = {Uniform convergence of a singular perturbation problem},
   JOURNAL = {Comm. Pure Appl. Math.},
  FJOURNAL = {Communications on Pure and Applied Mathematics},
    VOLUME = {48},
      YEAR = {1995},
    NUMBER = {1},
     PAGES = {1--12},
      ISSN = {0010-3640,1097-0312},
   MRCLASS = {49J45 (49Q20)},
  MRNUMBER = {1310848},
MRREVIEWER = {T.\ Zolezzi},
       DOI = {10.1002/cpa.3160480101},
       URL = {https://doi.org/10.1002/cpa.3160480101},
}

@article {MR4999779,
    AUTHOR = {Fonseca, Irene and Kreutz, Leonard and Leoni, Giovanni},
     TITLE = {Second-order {$\Gamma$}-limit for the {C}ahn-{H}illiard
              functional with {D}irichlet boundary conditions, {I}},
   JOURNAL = {Calc. Var. Partial Differential Equations},
  FJOURNAL = {Calculus of Variations and Partial Differential Equations},
    VOLUME = {65},
      YEAR = {2026},
    NUMBER = {1},
     PAGES = {Paper No. 8, 50},
      ISSN = {0944-2669,1432-0835},
   MRCLASS = {49J45 (35B25 49Q20)},
  MRNUMBER = {4999779},
       DOI = {10.1007/s00526-025-03164-6},
       URL = {https://doi.org/10.1007/s00526-025-03164-6},
}

@article {MR5103957,
    AUTHOR = {Fonseca, Irene and Kreutz, Leonard and Leoni, Giovanni},
     TITLE = {Second-order {$\Gamma$}-limit for the {C}ahn-{H}illiard
              functional with {D}irichlet boundary conditions, {II}},
   JOURNAL = {Calc. Var. Partial Differential Equations},
  FJOURNAL = {Calculus of Variations and Partial Differential Equations},
    VOLUME = {65},
      YEAR = {2026},
    NUMBER = {8},
     PAGES = {Paper No. 237, 35},
      ISSN = {0944-2669,1432-0835},
   MRCLASS = {49J45 (35B25 49Q20)},
  MRNUMBER = {5103957},
       DOI = {10.1007/s00526-026-03392-4},
       URL = {https://doi.org/10.1007/s00526-026-03392-4},
}

@article {MR252813,
    AUTHOR = {Berger, M. S. and Fraenkel, L. E.},
     TITLE = {On the asymptotic solution of a nonlinear {D}irichlet problem},
   JOURNAL = {J. Math. Mech.},
  FJOURNAL = {J. Math. Mech.},
    VOLUME = {19},
      YEAR = {1969/70},
     PAGES = {553--585},
   MRCLASS = {35.14},
  MRNUMBER = {252813},
MRREVIEWER = {D.\ E.\ Edmunds},
}

@article {MR4972745,
    AUTHOR = {Ganedi, Likhit and Marveggio, Alice and Stinson, Kerrek},
     TITLE = {Convergence of a heterogeneous {A}llen-{C}ahn equation to
              weighted mean curvature flow},
   JOURNAL = {Adv. Calc. Var.},
  FJOURNAL = {Advances in Calculus of Variations},
    VOLUME = {18},
      YEAR = {2025},
    NUMBER = {4},
     PAGES = {1301--1325},
      ISSN = {1864-8258,1864-8266},
   MRCLASS = {35A15 (35A02 35D30 35K57 49J45 53E10 74A50)},
  MRNUMBER = {4972745},
MRREVIEWER = {Raffaele\ Folino},
       DOI = {10.1515/acv-2024-0123},
       URL = {https://doi.org/10.1515/acv-2024-0123},
}

@article {MR4633768,
    AUTHOR = {Cristoferi, Riccardo and Fonseca, Irene and Ganedi, Likhit},
     TITLE = {Homogenization and phase separation with space dependent
              wells: the subcritical case},
   JOURNAL = {Arch. Ration. Mech. Anal.},
  FJOURNAL = {Archive for Rational Mechanics and Analysis},
    VOLUME = {247},
      YEAR = {2023},
    NUMBER = {5},
     PAGES = {Paper No. 94, 48},
      ISSN = {0003-9527,1432-0673},
   MRCLASS = {49J45 (49J10 74Q05)},
  MRNUMBER = {4633768},
MRREVIEWER = {Valerio\ Pagliari},
       DOI = {10.1007/s00205-023-01920-6},
       URL = {https://doi.org/10.1007/s00205-023-01920-6},
}

@article {MR4898688,
    AUTHOR = {Cristoferi, Riccardo and Fonseca, Irene and Ganedi, Likhit},
     TITLE = {Homogenization and phase separation with fixed wells---the
              supercritical case},
   JOURNAL = {SIAM J. Math. Anal.},
  FJOURNAL = {SIAM Journal on Mathematical Analysis},
    VOLUME = {57},
      YEAR = {2025},
    NUMBER = {2},
     PAGES = {2138--2173},
      ISSN = {0036-1410,1095-7154},
   MRCLASS = {49J45 (74A40 74Q05)},
  MRNUMBER = {4898688},
MRREVIEWER = {Chiara\ Gavioli},
       DOI = {10.1137/23M1571861},
       URL = {https://doi.org/10.1137/23M1571861},
}

@article {MR4280521,
    AUTHOR = {Cristoferi, Riccardo and Gravina, Giovanni},
     TITLE = {Sharp interface limit of a multi-phase transitions model under
              nonisothermal conditions},
   JOURNAL = {Calc. Var. Partial Differential Equations},
  FJOURNAL = {Calculus of Variations and Partial Differential Equations},
    VOLUME = {60},
      YEAR = {2021},
    NUMBER = {4},
     PAGES = {Paper No. 142, 62},
      ISSN = {0944-2669,1432-0835},
   MRCLASS = {49J45 (26B30 34D15 49J10 76T06)},
  MRNUMBER = {4280521},
       DOI = {10.1007/s00526-021-02008-3},
       URL = {https://doi.org/10.1007/s00526-021-02008-3},
}

@article {MR930124,
    AUTHOR = {Sternberg, Peter},
     TITLE = {The effect of a singular perturbation on nonconvex variational
              problems},
   JOURNAL = {Arch. Rational Mech. Anal.},
  FJOURNAL = {Archive for Rational Mechanics and Analysis},
    VOLUME = {101},
      YEAR = {1988},
    NUMBER = {3},
     PAGES = {209--260},
      ISSN = {0003-9527},
   MRCLASS = {49A50 (49F10 76A02)},
  MRNUMBER = {930124},
MRREVIEWER = {Luciano\ Modica},
       DOI = {10.1007/BF00253122},
       URL = {https://doi.org/10.1007/BF00253122},
}

@article {MR1036589,
    AUTHOR = {Bouchitt\'e, Guy},
     TITLE = {Singular perturbations of variational problems arising from a
              two-phase transition model},
   JOURNAL = {Appl. Math. Optim.},
  FJOURNAL = {Applied Mathematics and Optimization},
    VOLUME = {21},
      YEAR = {1990},
    NUMBER = {3},
     PAGES = {289--314},
      ISSN = {0095-4616,1432-0606},
   MRCLASS = {49J45 (35B25 49Q25 80A15)},
  MRNUMBER = {1036589},
MRREVIEWER = {E.\ Acerbi},
       DOI = {10.1007/BF01445167},
       URL = {https://doi.org/10.1007/BF01445167},
}

@article {MR3393249,
    AUTHOR = {Alikakos, Nicholas D. and Fusco, Giorgio},
     TITLE = {Density estimates for vector minimizers and applications},
   JOURNAL = {Discrete Contin. Dyn. Syst.},
  FJOURNAL = {Discrete and Continuous Dynamical Systems},
    VOLUME = {35},
      YEAR = {2015},
    NUMBER = {12},
     PAGES = {5631--5663},
      ISSN = {1078-0947,1553-5231},
   MRCLASS = {35J47 (35J50 35J57)},
  MRNUMBER = {3393249},
       DOI = {10.3934/dcds.2015.35.5631},
       URL = {https://doi.org/10.3934/dcds.2015.35.5631},
}

@article {MR3890785,
    AUTHOR = {Dipierro, Serena and Farina, Alberto and Valdinoci, Enrico},
     TITLE = {Density estimates for degenerate double-well potentials},
   JOURNAL = {SIAM J. Math. Anal.},
  FJOURNAL = {SIAM Journal on Mathematical Analysis},
    VOLUME = {50},
      YEAR = {2018},
    NUMBER = {6},
     PAGES = {6333--6347},
      ISSN = {0036-1410,1095-7154},
   MRCLASS = {35J61 (35J20 35J62 35J70 35J75 82B26)},
  MRNUMBER = {3890785},
MRREVIEWER = {Tatsuya\ Watanabe},
       DOI = {10.1137/17M114933X},
       URL = {https://doi.org/10.1137/17M114933X},
}

@article {MR5016077,
    AUTHOR = {Dipierro, Serena and Farina, Alberto and Giacomin, Giovanni
              and Valdinoci, Enrico},
     TITLE = {Density estimates for a (non)local variational model with
              degenerate double-well potential},
   JOURNAL = {Calc. Var. Partial Differential Equations},
  FJOURNAL = {Calculus of Variations and Partial Differential Equations},
    VOLUME = {65},
      YEAR = {2026},
    NUMBER = {2},
     PAGES = {Paper No. 66, 60},
      ISSN = {0944-2669,1432-0835},
   MRCLASS = {49J45 (35R11 49J10 49N60)},
  MRNUMBER = {5016077},
       DOI = {10.1007/s00526-025-03246-5},
       URL = {https://doi.org/10.1007/s00526-025-03246-5},
}

@article {MR2413100,
    AUTHOR = {Farina, Alberto and Valdinoci, Enrico},
     TITLE = {Geometry of quasiminimal phase transitions},
   JOURNAL = {Calc. Var. Partial Differential Equations},
  FJOURNAL = {Calculus of Variations and Partial Differential Equations},
    VOLUME = {33},
      YEAR = {2008},
    NUMBER = {1},
     PAGES = {1--35},
      ISSN = {0944-2669,1432-0835},
   MRCLASS = {35J20 (35J60 35J70 49K20 74N15)},
  MRNUMBER = {2413100},
MRREVIEWER = {Marcelo\ F.\ Furtado},
       DOI = {10.1007/s00526-007-0146-1},
       URL = {https://doi.org/10.1007/s00526-007-0146-1},
}

@article {MR2099113,
    AUTHOR = {Valdinoci, Enrico},
     TITLE = {Plane-like minimizers in periodic media: jet flows and
              {G}inzburg-{L}andau-type functionals},
   JOURNAL = {J. Reine Angew. Math.},
  FJOURNAL = {Journal f\"ur die Reine und Angewandte Mathematik. [Crelle's
              Journal]},
    VOLUME = {574},
      YEAR = {2004},
     PAGES = {147--185},
      ISSN = {0075-4102,1435-5345},
   MRCLASS = {58E50 (35B15 35J20 35J60 49J10 76D25 76M30)},
  MRNUMBER = {2099113},
MRREVIEWER = {Stanley\ A.\ Alama},
       DOI = {10.1515/crll.2004.068},
       URL = {https://doi.org/10.1515/crll.2004.068},
}

@article {MR2873236,
    AUTHOR = {Savin, Ovidiu and Valdinoci, Enrico},
     TITLE = {Density estimates for a nonlocal variational model via the
              {S}obolev inequality},
   JOURNAL = {SIAM J. Math. Anal.},
  FJOURNAL = {SIAM Journal on Mathematical Analysis},
    VOLUME = {43},
      YEAR = {2011},
    NUMBER = {6},
     PAGES = {2675--2687},
      ISSN = {0036-1410,1095-7154},
   MRCLASS = {35R11},
  MRNUMBER = {2873236},
       DOI = {10.1137/110831040},
       URL = {https://doi.org/10.1137/110831040},
}

@article {MR3133422,
    AUTHOR = {Savin, Ovidiu and Valdinoci, Enrico},
     TITLE = {Density estimates for a variational model driven by the
              {G}agliardo norm},
   JOURNAL = {J. Math. Pures Appl. (9)},
  FJOURNAL = {Journal de Math\'ematiques Pures et Appliqu\'ees. Neuvi\`eme
              S\'erie},
    VOLUME = {101},
      YEAR = {2014},
    NUMBER = {1},
     PAGES = {1--26},
      ISSN = {0021-7824,1776-3371},
   MRCLASS = {49K10 (35B27 35J20 49J45 49N60)},
  MRNUMBER = {3133422},
MRREVIEWER = {Pietro\ Celada},
       DOI = {10.1016/j.matpur.2013.05.001},
       URL = {https://doi.org/10.1016/j.matpur.2013.05.001},
}

@article {MR2956322,
    AUTHOR = {Sire, Yannick and Valdinoci, Enrico},
     TITLE = {Density estimates for phase transitions with a trace},
   JOURNAL = {Interfaces Free Bound.},
  FJOURNAL = {Interfaces and Free Boundaries. Mathematical Analysis,
              Computation and Applications},
    VOLUME = {14},
      YEAR = {2012},
    NUMBER = {2},
     PAGES = {153--165},
      ISSN = {1463-9963,1463-9971},
   MRCLASS = {35J20 (35J70 35J75 58Exx)},
  MRNUMBER = {2956322},
       DOI = {10.4171/IFB/277},
       URL = {https://doi.org/10.4171/IFB/277},
}

@article {MR1261720,
    AUTHOR = {Bethuel, Fabrice and Brezis, Ha\"im and H\'elein,
              Fr\'ed\'eric},
     TITLE = {Asymptotics for the minimization of a {G}inzburg-{L}andau
              functional},
   JOURNAL = {Calc. Var. Partial Differential Equations},
  FJOURNAL = {Calculus of Variations and Partial Differential Equations},
    VOLUME = {1},
      YEAR = {1993},
    NUMBER = {2},
     PAGES = {123--148},
      ISSN = {0944-2669,1432-0835},
   MRCLASS = {35J20 (35B40 35J65 49J40)},
  MRNUMBER = {1261720},
MRREVIEWER = {Zhi\ Ren\ Jin},
       DOI = {10.1007/BF01191614},
       URL = {https://doi.org/10.1007/BF01191614},
}

@misc{DT25,
      title={Non-local non-homogeneous phase transitions: regularity of optimal profiles and sharp-interface limit}, 
      author={Elisa Davoli and Emanuele Tasso},
      year={2025},
      eprint={2412.11756},
      archivePrefix={arXiv},
      primaryClass={math.AP},
      url={https://arxiv.org/abs/2412.11756}, 
}

@book {MR737190,
    AUTHOR = {Gilbarg, David and Trudinger, Neil S.},
     TITLE = {Elliptic partial differential equations of second order},
    SERIES = {Grundlehren der mathematischen Wissenschaften [Fundamental
              Principles of Mathematical Sciences]},
    VOLUME = {224},
   EDITION = {Second},
 PUBLISHER = {Springer-Verlag, Berlin},
      YEAR = {1983},
     PAGES = {xiii+513},
      ISBN = {3-540-13025-X},
   MRCLASS = {35Jxx (35-01)},
  MRNUMBER = {737190},
MRREVIEWER = {O.\ John},
       DOI = {10.1007/978-3-642-61798-0},
       URL = {https://doi.org/10.1007/978-3-642-61798-0},
}

@article {MR3995036,
    AUTHOR = {Gravina, G. and Leoni, G.},
     TITLE = {Higher order gamma-limits for singularly perturbed
              {D}irichlet-{N}eumann problems},
   JOURNAL = {SIAM J. Math. Anal.},
  FJOURNAL = {SIAM Journal on Mathematical Analysis},
    VOLUME = {51},
      YEAR = {2019},
    NUMBER = {4},
     PAGES = {3337--3372},
      ISSN = {0036-1410},
   MRCLASS = {49J45 (35B25 35J25 49J10)},
  MRNUMBER = {3995036},
MRREVIEWER = {V. A. Sobolev},
       DOI = {10.1137/18M1219084},
       URL = {https://doi.org/10.1137/18M1219084},
}

@book {EG,
    AUTHOR = {Evans, Lawrence C. and Gariepy, Ronald F.},
     TITLE = {Measure theory and fine properties of functions},
    SERIES = {Textbooks in Mathematics},
   EDITION = {Revised},
 PUBLISHER = {CRC Press, Boca Raton, FL},
      YEAR = {2015},
     PAGES = {xiv+299},
      ISBN = {978-1-4822-4238-6},
   MRCLASS = {28-01},
  MRNUMBER = {3409135},
}
\end{document}